\documentclass[11pt]{amsart}

\usepackage{mathtools,amssymb,enumitem,needspace}
\usepackage[mathscr]{eucal}
\usepackage[pdftex,pagebackref,bookmarksnumbered,bookmarksopen,colorlinks,citecolor=blue,linkcolor=blue]{hyperref}

\newtheorem{theorem}{Theorem}[section]
\newtheorem{lemma}[theorem]{Lemma}
\newtheorem{corollary}[theorem]{Corollary}
\theoremstyle{definition}
\newtheorem{proposition}[theorem]{Proposition}

\theoremstyle{remark}
\newtheorem{remark}[theorem]{Remark}
\numberwithin{equation}{section}

\newlist{theoremitems}{enumerate}{1}
\setlist[theoremitems]{label=\textup{(\roman*)},ref=(\roman*),leftmargin=2.3em,topsep=.3em,itemsep=.4em,parsep=0pt}

\newcommand{\Z}{\mathbb{Z}}
\newcommand{\R}{\mathbb{R}}
\newcommand{\C}{\mathbb{C}}
\newcommand{\N}{\mathbb{N}}
\newcommand{\Q}{\mathbb{Q}}

\newcommand{\G}{\mathbb{G}}
\newcommand{\D}{\mathcal{D}}
\newcommand{\Rad}{\mathcal{R}}
\newcommand{\K}{\mathcal{K}}
\newcommand{\A}{\mathcal{A}}
\newcommand{\M}{\mathcal{M}}
\newcommand{\ind}{\mathbf{1}}
\newcommand{\dd}{\mathrm{d}}
\newcommand{\gflat}[1]{g^{\flat}_{#1}}
\newcommand{\gsharp}[1]{g^{\sharp}_{#1}}
\newcommand{\sumstar}{\sideset{}{^{*}}\sum}
\DeclareMathOperator{\ord}{ord}
\DeclareMathOperator{\supp}{supp}
\DeclarePairedDelimiter{\abs}{\lvert}{\rvert}
\DeclarePairedDelimiter{\norm}{\lVert}{\rVert}
\newcommand{\step}[1]{\smallskip\noindent\textit{#1}\enspace}

\hypersetup{pdftitle={Endpoint weak-type bounds for the discrete spherical maximal function}}

\begin{document}

\author{Xudong Lai and Siyu Liu}

\address{Xudong Lai:
Institute for Advanced Study in Mathematics\\
Harbin Institute of Technology\\
Harbin
150001\\
China;
Zhengzhou Advanced Research Institute\\
Harbin Institute of Technology\\
Zhengzhou
450000\\
China}
\email{xudonglai@hit.edu.cn\ xudonglai@mail.bnu.edu.cn}

\address{Siyu Liu:
Institute for Advanced Study in Mathematics\\
Harbin Institute of Technology\\
Harbin
150001\\
China}
\email{syliu@stu.hit.edu.cn\ siyulliu@icloud.com}

\title[Endpoint bounds for the discrete spherical maximal function]%
{Endpoint weak-type bounds for the\\ discrete spherical maximal function}


\begin{abstract}
For every integer $d\ge5$, we prove that the discrete spherical maximal
operator on $\Z^d$, with the supremum taken over all positive integral
squared radii, is of weak type $(p_d,p_d)$ at $p_d=d/(d-2)$. This extends
Ionescu's endpoint estimate for characteristic functions to all
$f\in\ell^{p_d}(\Z^d)$ and completes the classification of diagonal
$\ell^u$ bounds begun by Magyar, Stein and Wainger. 
\end{abstract}

\maketitle

\section{Introduction}\label{sec:intro}

We study the maximal function of discrete spherical averages on $\Z^d$
at the critical exponent $d/(d-2)$, where $d\ge5$ is an integer.

\subsection{The main result}\label{subsec:main}

Let $\N=\{1,2,3,\dots\}$. For $z\in\R^d$ we
write $\abs{z}$ for the Euclidean norm of $z$. For $m\in\N$ let
\[
  N_d(m)=\#\bigl\{z\in\Z^d:\abs{z}^2=m\bigr\}
\]
be the number of lattice points on the sphere of radius $\sqrt m$ centred at
the origin. For $d\ge5$ there are constants $0<c_d\le C_d<\infty$,
depending only on $d$, such that
\begin{equation}\label{eq:reps}
  c_d\,m^{(d-2)/2}\;\le\;N_d(m)\;\le\;C_d\,m^{(d-2)/2}
  \qquad\text{for every } m\in\N ;
\end{equation}
see \cite[pp.~190 and~198]{MSW} and \cite{Walfisz}. For a function
$f:\Z^d\to\C$, an integer $m\in\N$ and a point $x\in\Z^d$ we define the
spherical average $A_mf:\Z^d\to\C$ and the spherical maximal function
$A_*f:\Z^d\to[0,\infty]$ by
\[
  A_mf(x)=\frac{1}{N_d(m)}\sum_{\substack{z\in\Z^d\\ \abs{z}^2=m}}f(x-z),
  \qquad
  A_*f(x)=\sup_{m\in\N}A_m\abs{f}(x).
\]
All $\ell^u$ norms on $\Z^d$ are taken with respect to counting measure. Our
main result is the following endpoint estimate.

\begin{theorem}\label{thm:main}
Let $d\ge5$ be an integer and let $p_d=d/(d-2)$. There exists a constant
$C_d<\infty$, depending only on $d$, such that for every $f\in\ell^{p_d}(\Z^d)$
and every $\lambda>0$,
\begin{equation}\label{eq:main}
  \#\bigl\{x\in\Z^d:A_*f(x)>\lambda\bigr\}
  \;\le\; C_d\,\lambda^{-p_d}\sum_{y\in\Z^d}\abs{f(y)}^{p_d} .
\end{equation}
\end{theorem}

In the dual formulation of Theorem~\ref{thm:main}, we prescribe a radius
at each centre $x$ in a finite set $E\subset\Z^d$ and sum the resulting
probability measures.

\begin{corollary}\label{cor:adjoint}
Let $d\ge5$ be an integer and let $p'_d=d/2$ be the exponent conjugate
to $p_d$. There exists a constant $C_d<\infty$ such that for every finite
set $E\subset\Z^d$ and every choice of integers $m_x\in\N$, $x\in E$,
the function
\[
  K_E:\Z^d\to[0,\infty),\qquad
  K_E(y)=\sum_{x\in E}\frac{\ind_{\{\abs{x-y}^2=m_x\}}}{N_d(m_x)},
\]
satisfies
\begin{equation}\label{eq:adjoint}
  \norm{K_E}_{\ell^{p'_d}(\Z^d)}\le C_d\,\abs{E}^{1/p'_d}.
\end{equation}
\end{corollary}

In Section~\ref{subsec:proof-main} we deduce Theorem~\ref{thm:main} and
Corollary~\ref{cor:adjoint} from the four propositions stated in
Section~\ref{subsec:four}. We prove these propositions in
Sections~\ref{sec:large}--\ref{sec:adjoint}.

\subsection{Background}\label{subsec:background}

Magyar, Stein and Wainger~\cite{MSW} proved that, for $d\ge5$, the operator
$A_*$ is bounded on $\ell^u(\Z^d)$ for every $u>p_d$. As they observed,
the point mass $\delta_0=\ind_{\{0\}}$ shows that the range $u>p_d$ is
sharp. For $x\in\Z^d\setminus\{0\}$ the only sphere centred
at $x$ which contains the origin has squared radius $\abs{x}^2$, so that,
by~\eqref{eq:reps},
\[
  A_*\delta_0(x)=\frac{1}{N_d(\abs{x}^2)},
  \qquad
  C_d^{-1}\abs{x}^{2-d}\le A_*\delta_0(x)\le c_d^{-1}\abs{x}^{2-d}.
\]
Consequently $\#\{x:A_*\delta_0(x)>\lambda\}\ge c\,\lambda^{-p_d}$ for
all sufficiently small $\lambda>0$, with $c>0$ depending only on $d$, and
$\sum_{x}A_*\delta_0(x)^{p_d}=\infty$. The lower bound for the level sets
rules out weak type $(u,u)$ for $u<p_d$, while the divergent sum rules
out boundedness on $\ell^{p_d}(\Z^d)$.

At the endpoint $p_d$, Ionescu~\cite{Ionescu} proved that $A_*$ is of
restricted weak type $(p_d,p_d)$. That is, the
inequality~\eqref{eq:main} holds for all characteristic
functions $f=\ind_F$ of finite sets $F\subset\Z^d$. Equivalently, $A_*$ maps
the Lorentz space $\ell^{p_d,1}(\Z^d)$ to $\ell^{p_d,\infty}(\Z^d)$.
Hughes~\cite{Hughes} proved restricted weak-type estimates for the
$k$-spherical maximal functions. The endpoint sparse bound of Kesler,
Lacey and Mena~\cite{KLM} for characteristic functions also implies
Ionescu's inequality.

Applying Ionescu's estimate separately to the dyadic level sets of
$\abs{f}$ and summing gives a bound in terms of
$\norm{f}_{\ell^{p_d,1}(\Z^d)}$. In~\eqref{eq:main} we obtain a bound
in terms of $\norm{f}_{\ell^{p_d}(\Z^d)}$. Combining Theorem~\ref{thm:main}
with the strong-type theorem of Magyar, Stein and Wainger and the
example of $\delta_0$, we conclude that for $d\ge5$ and $1\le u<\infty$,
$A_*$ is of weak type
$(u,u)$ if and only if $u\ge p_d$, and of strong type $(u,u)$ if and only
if $u>p_d$.

For $1\le d\le4$, we define $A_m$ only for $m\in\N$ with $N_d(m)\ge1$
and take the supremum over those $m$ in the definition of $A_*$.
By~\cite[\S 8]{MSW} one has
$1\le N_d(4^k)\le 24$ for every $k\in\N$, so that
$A_*\delta_0(x)\ge 1/24$ at the infinitely many points
$x=(2^k,0,\dots,0)$, $k\in\N$, and $A_*$ is not of weak type $(u,u)$ for any
$u<\infty$.

\subsection{Outline of the proof}\label{subsec:outline}

Fix $\lambda>0$ and a finitely supported function $f:\Z^d\to\C$.
We estimate the level set in~\eqref{eq:main} by splitting $g=\abs{f}$
at a height that depends on the radius. For $r=\sqrt m$ with $m\in\N$,
let $B_r$ denote $A_m$ with the weight $1/N_d(m)$ replaced by $r^{2-d}$,
as allowed by~\eqref{eq:reps}. Write $\D=\{2^j:j\in\Z,\ j\ge0\}$ for
the set of dyadic scales. Each such radius $r$ determines a unique
$R\in\D$ with $R\le r<2R$. Let $\gsharp{R}$ be $g$ restricted to
$\{g>\lambda R^{2(d-2)/3}\}$ and put
$\gflat{R}=g-\gsharp{R}$. We estimate $B_r\gsharp{R}$ by counting
lattice points and approximate $B_r\gflat{R}$ by $V_r\gflat{R}$, where
$V_r$ is a convolution operator. To apply duality to a single function
$g$ for all radii, we write $V_r\gflat{R}=V_rg-V_r\gsharp{R}$. Thus
\begin{equation}\label{eq:four-intro}
  B_rg \;=\; B_r\gsharp{R}\;+\;(B_r-V_r)\gflat{R}\;+\;V_rg\;-\;V_r\gsharp{R}
\end{equation}
and it suffices to bound the level set at height $\lambda$ for each
of the four terms in~\eqref{eq:four-intro}. More precisely, for
$B_r\gsharp{R}$, $(B_r-V_r)\gflat{R}$, $V_rg$ and $V_r\gsharp{R}$,
we take the supremum of the absolute value over all admissible radii
$r$ and bound the cardinality of the resulting level set by
$C_d\lambda^{-p_d}\sum_{y\in\Z^d}g(y)^{p_d}$.

Suppose $B_r\gsharp{R}(x)>\lambda$ at $x\in\Z^d$. Since each nonzero
summand exceeds $2^{2-d}\lambda R^{-(d-2)/3}$, we can select at most
$\lceil R^{(d-2)/3}\rceil$ points contributing more than $2^{2-d}\lambda$
in total. By duality it suffices to prove the analogue of~\eqref{eq:adjoint}
with each spherical measure restricted to the selected points and with
weight $r^{2-d}$ at each point (Proposition~\ref{prop:selection}).
To estimate the overlap of the spheres, we count triples of distinct
lattice points on a common sphere. Such a triple is noncollinear, so
the centre satisfies two independent linear equations. Counting the
pairs consisting of a centre and a triple in two ways
(Lemma~\ref{lem:incidence}), we bound the total weight at points
that lie on many spheres. At points of lower multiplicity we use the
bound $\lceil R^{(d-2)/3}\rceil$ on the number of selected points per sphere.

In the circle method approximation of Magyar, Stein and Wainger, a
rational frequency $\gamma\in\Q^d$ occurs with every denominator divisible
by its \emph{order}, the least $n\in\N$ with $n\gamma\in\Z^d$. To construct
$V_r$, we keep denominators $q\le R^{2/3}$. For every occurrence of
$\gamma$ we smooth the spherical measure of radius $r$ at scale
$nR^{1/3}$, independently of $q$. We can therefore write the contribution
of all frequencies of order $n$ to the kernel of $V_r$ as the product of
an $n\Z^d$-periodic function and a single smoothed spherical measure.

A larger smoothing width reduces our bound for the column sums of the
kernel of $V_r$ but increases the error bound for $B_r-V_r$
(Remark~\ref{rem:parameters}). With the choice $nR^{1/3}$, the maximal
operator for $B_r-V_r$ over $R\le r<2R$ has $\ell^2$ norm at most
$C_dR^{-(d-4)/3}$ (Proposition~\ref{prop:approx}). Over the same radii
the maximal operator for $V_r$ has $\ell^1$ norm at most $C_dR^{4/3}$
by Proposition~\ref{prop:column}. We apply Chebyshev's inequality in
$\ell^2$ to the supremum of $\abs{(B_r-V_r)\gflat{R}}$ and in $\ell^1$
to the supremum of $\abs{V_r\gsharp{R}}$. After summation over $R$, each
$y\in\Z^d$ with $u=g(y)/\lambda>0$ contributes at most
\[
  C_d\sum_{R\in\D}
  \min\bigl\{u^2 R^{-2(d-4)/3},\,u R^{4/3}\bigr\}
  \le C'_d\,u^{p_d}
\]
to the sum of the two level set bounds. Indeed, for
$u\le R^{2(d-2)/3}$ we use $u^2 R^{-2(d-4)/3}$, and for
$u>R^{2(d-2)/3}$ we use $uR^{4/3}$. The two expressions agree at
$R=u^{3/(2(d-2))}$, where their common value is $u^{p_d}$.
Below $R=u^{3/(2(d-2))}$ the minimum decreases by a factor $2^{-4/3}$
when $R$ is halved. Above that scale it decreases by a factor
$2^{-2(d-4)/3}$ when $R$ is doubled.

It remains to estimate $\sup_r\abs{V_rg}$. As in~\eqref{eq:adjoint},
we sum the kernels of $V_r$ over a finite set $E\subset\Z^d$, allowing
a different radius and a complex coefficient of modulus at most one at
each centre (Proposition~\ref{prop:adjoint}). Fix an order $n\in\N$.
For each multiple $q$ of $n$, the characters $m\mapsto e^{-2\pi i ma/q}$
are orthogonal on $\Z/q\Z$ as $a$ ranges over the reduced residue
classes. We use this orthogonality in the squared radius $m$ to estimate
the periodic factor and Stein's spherical maximal theorem to estimate
the smoothed measure. The contribution of order $n$ to the kernel sum has
$\ell^{p'_d}$ norm at most $C_d n^{-1}\abs{E}^{1/p'_d}$.
Summing these bounds over $n$ would give a logarithmic loss.

We therefore group the orders $M\le n<2M$ for dyadic $M\ge1$.
Since $n\le R^{2/3}$, the smoothing width $nR^{1/3}$ is at least $n^{3/2}$.
We choose the smoothing function so that at each frequency $\xi\in\R^d$
only rational points of orders $M\le n<2M$ within the cube of side
$\tfrac1{50}M^{-3/2}$ centred at $\xi$ can contribute to this group,
regardless of the radii. These points lie on a line (Lemma~\ref{lem:line}).
Otherwise three of them would project onto some coordinate plane
to form a triangle of positive area. Clearing denominators shows that
its area is at least $1/(16M^3)$, which exceeds the area of the projected cube.

Distinct points on the line are at least $1/(4M^2)$ apart, and each has
a unique order. Thus at any frequency at most $C_d M^{1/2}$ of the $M$
orders contribute. By Cauchy--Schwarz and Plancherel, the $\ell^2$
bound for the sum over $M\le n<2M$ improves by a factor $M^{-1/4}$
over the bound obtained by the triangle inequality. Interpolating
with the $\ell^{2d/3}$ bound from the triangle inequality, we obtain
an $\ell^{p'_d}$ bound of $C_d M^{-1/(4(d-3))}\abs{E}^{1/p'_d}$ for
the same sum. Summation over dyadic $M$ proves the adjoint estimate
for $V_r$ and completes the proof of~\eqref{eq:main}.

\subsection{Notation and conventions}\label{subsec:notation}

\subsubsection*{General notation}
We write $\N=\{1,2,3,\dots\}$. For $x\in\R^d$, $\abs{x}$ is the Euclidean
norm and $\abs{x}_\infty=\max_{1\le i\le d}\abs{x_i}$ is the maximum norm.
For a finite set $E$ we write $\abs{E}$ or $\#E$ for its cardinality. The
indicator function of a set $F$ is denoted by $\ind_F$. For
$1\le u\le\infty$ and $f:\Z^d\to\C$ we write
$\norm{f}_{u}=\norm{f}_{\ell^u(\Z^d)}$, where $\Z^d$ carries counting
measure. For $t\in\R$ we put $e(t)=e^{2\pi it}$.

\subsubsection*{Constants}
The dimension $d\ge5$ is fixed. The letters $C_d$ and $c_d$ denote positive
finite constants that may vary from line to line. They depend only on
$d$ and the smooth functions $\Psi$, $\chi$ and $\psi$ fixed in
Sections~\ref{subsec:approx-msw}, \ref{subsec:model}
and~\ref{subsec:single-order}, respectively. We write $C_{d,t}$ when
the constant also depends on a parameter $t$.

\subsubsection*{Fourier transforms}
For a finitely supported (or summable) function $F:\Z^d\to\C$ and for an
integrable function $f:\R^d\to\C$ we define
\[
  \widehat F(\xi)=\sum_{z\in\Z^d}F(z)\,e(-z\cdot\xi),
  \qquad
  \widehat f(\xi)=\int_{\R^d}f(u)\,e(-u\cdot\xi)\,\dd u,
  \qquad \xi\in\R^d .
\]
The function $\widehat F$ is $\Z^d$-periodic, and Plancherel's theorem
reads $\norm{F}_2^2=\int_{[0,1)^d}\abs{\widehat F(\xi)}^2\,\dd\xi$.
Accordingly, the map $F\mapsto\widehat F$ extends to a unitary operator from
$\ell^2(\Z^d)$ onto $L^2([0,1)^d)$, and we use the same notation
$\widehat F$ for $F\in\ell^2(\Z^d)$. The Fourier transform of a finite Borel measure $\mu$ on $\R^d$ is
$\widehat\mu(\xi)=\int_{\R^d}e(-u\cdot\xi)\,\dd\mu(u)$. For a Schwartz
function $f:\R^d\to\C$ the Poisson summation formula states that
\begin{equation}\label{eq:poisson}
  \sum_{z\in\Z^d}f(z)\,e(-z\cdot\xi)=\sum_{k\in\Z^d}\widehat f(\xi+k),
  \qquad\xi\in\R^d .
\end{equation}
The convolution of $K\in\ell^1(\Z^d)$ and $F\in\ell^u(\Z^d)$ is
$(K*F)(x)=\sum_{y\in\Z^d}K(x-y)F(y)$. If $m:\R^d\to\C$ is a bounded
measurable $\Z^d$-periodic function, the operator $T$ on $\ell^2(\Z^d)$
defined by $\widehat{TF}=m\widehat F$ is called the operator with
multiplier $m$. By Plancherel's theorem,
$\norm{TF}_2\le\norm{m}_{L^\infty}\norm{F}_2$.

\subsubsection*{Spheres}
For $r>0$ we denote by $\sigma_r$ the rotation-invariant Borel probability
measure on the sphere $\{u\in\R^d:\abs{u}=r\}$. By scaling,
\begin{equation}\label{eq:sigma-scaling}
  \widehat{\sigma_r}(\xi)=\widehat{\sigma_1}(r\xi),\qquad \xi\in\R^d .
\end{equation}

\subsubsection*{Cardinality of level sets}
To prove $\abs{\Omega}\le N$ for a set $\Omega\subset\Z^d$ and a finite
number $N\ge0$, it suffices to prove $\abs{E}\le N$ for every finite
subset $E\subset\Omega$. We use this observation when the finiteness
of $\Omega$ is itself a consequence of the estimate.

\section{Reduction of the main theorem to four estimates}\label{sec:reduction}

Throughout the paper $d\ge5$ is a fixed integer, and
\[
  p_d=\frac{d}{d-2},\qquad p'_d=\frac{d}{2},\qquad
  \frac{1}{p_d}+\frac{1}{p'_d}=1 .
\]
We deduce Theorem~\ref{thm:main} and Corollary~\ref{cor:adjoint} from
four estimates, one for each term on the right of~\eqref{eq:four-intro}.
We first define the truncations $\gflat{R}$ and $\gsharp{R}$ of
$g=\abs{f}$ and construct the convolution operators $V_r$.

\subsection{Decomposition of \texorpdfstring{$g$}{g} and construction of the model operators}\label{subsec:model}
\label{subsec:blocks}\label{subsec:truncation}

We group radii in dyadic intervals so that we can use one truncation
height throughout each interval. Let $\Rad$ denote the set of admissible
radii, $\D$ the set of dyadic scales and $\Rad_R$ the set of radii at
scale $R\in\D$. Thus
\begin{gather*}
  \Rad=\{r\in(0,\infty):r^2\in\N\},\qquad
  \D=\{2^j:j\in\Z,\ j\ge0\},\\
  \Rad_R=\{r\in\Rad:R\le r<2R\}\qquad(R\in\D).
\end{gather*}
Every $r\in\Rad$ satisfies $r\ge1$ and therefore belongs to $\Rad_R$ for
exactly one $R\in\D$. For $r\in\Rad$ and $f:\Z^d\to\C$ we define
the normalised average $B_rf:\Z^d\to\C$ by
\begin{equation}\label{eq:B}
  B_rf(x)=r^{2-d}\sum_{\substack{z\in\Z^d\\ \abs{z}=r}}f(x-z),
  \qquad x\in\Z^d .
\end{equation}
Thus $B_r=r^{2-d}N_d(r^2)\,A_{r^2}$, and the lower bound in~\eqref{eq:reps}
gives, for every $f:\Z^d\to\C$, every $r\in\Rad$ and every $x\in\Z^d$,
\begin{equation}\label{eq:A-vs-B}
  A_{r^2}\abs{f}(x)\le c_d^{-1}\,B_r\abs{f}(x).
\end{equation}

Fix $\lambda>0$, $R\in\D$ and a function $g:\Z^d\to[0,\infty)$.
We split $g$ at height $\lambda R^\alpha$. For the truncation exponent
$\alpha$ and the decay exponent $\eta$ in~\eqref{eq:approx}, we take
\begin{equation}\label{eq:exponents}
  \alpha=\frac{2(d-2)}{3},\qquad \eta=\frac{d-4}{3}.
\end{equation}
Since $d\ge5$, we have $\alpha>0$ and $\eta>0$. We define
$\gflat{R},\gsharp{R}:\Z^d\to[0,\infty)$ by
\begin{equation}\label{eq:trunc}
  \gflat{R}(y)=g(y)\,\ind_{\{g(y)\le\lambda R^{\alpha}\}},\qquad
  \gsharp{R}(y)=g(y)\,\ind_{\{g(y)>\lambda R^{\alpha}\}},
  \qquad y\in\Z^d .
\end{equation}
Thus $g=\gflat{R}+\gsharp{R}$. We suppress the dependence of $\gflat{R}$
and $\gsharp{R}$ on $\lambda$ in the notation.

At the threshold $\lambda R^\alpha$, the quadratic expression in
$g(y)/\lambda$ used for $(B_r-V_r)\gflat{R}$ in Section~\ref{subsec:outline}
agrees with the linear expression used for $V_r\gsharp{R}$.
Indeed, if $y\in\Z^d$ and $g(y)=\lambda R^\alpha$, then
\[
  \Bigl(\frac{g(y)}{\lambda}\Bigr)^2 R^{-2\eta}
  =R^{2\alpha-2\eta}=R^{\alpha+4/3}
  =\frac{g(y)}{\lambda}R^{4/3}
  =\Bigl(\frac{g(y)}{\lambda}\Bigr)^{p_d} .
\]
For the sums over $R$ in Sections~\ref{subsec:proof-main}
and~\ref{subsec:selection-proof}, we record the identities
\begin{equation}\label{eq:exponent-identities}
  \frac{4}{3\alpha}=\frac{2}{d-2}=p_d-1,\qquad
  \frac{2\eta}{\alpha}=\frac{d-4}{d-2}=2-p_d,\qquad
  \alpha=\frac43\,(p'_d-1).
\end{equation}

For $r\in\Rad_R$ we approximate $B_r\gflat{R}$ by $V_r\gflat{R}$.
To construct the kernel of $V_r$, we group the rational frequencies by
their order as in Section~\ref{subsec:outline}. For each order we need
a periodic arithmetic factor and a smoothed spherical measure.
In Section~\ref{sec:approx} we derive the formula for $V_r$ from the
circle method approximation of Magyar, Stein and Wainger.

\subsubsection*{Arithmetic factors}
For $q\in\N$, $a\in\Z$ with $\gcd(a,q)=1$, and $\ell\in\Z^d$, the normalised
Gauss sum is
\begin{equation}\label{eq:gauss-def}
  G(a/q,\ell)=q^{-d}\sum_{z\in(\Z/q\Z)^d}
     e\Bigl(\frac{a\abs{z}^2+\ell\cdot z}{q}\Bigr).
\end{equation}
The summand depends only on the class of $z$ modulo $q\Z^d$, and
$G(a/q,\ell)$ depends only on the classes of $a$ modulo $q$ and of $\ell$
modulo $q\Z^d$. The symbol $\sumstar_{a \bmod q}$ denotes a sum over
$a\in\{1,\dots,q\}$ with $\gcd(a,q)=1$. There are at most $q$ such
terms. We shall use the following bound for $G(a/q,\ell)$ in
Sections~\ref{sec:approx} and~\ref{sec:arithmetic}.

\begin{lemma}\label{lem:gauss}
For every $q\in\N$, every $a\in\Z$ with $\gcd(a,q)=1$ and every
$\ell\in\Z^d$,
\begin{equation}\label{eq:gauss}
  \abs{G(a/q,\ell)}\le 2^{d/2}\,q^{-d/2}.
\end{equation}
\end{lemma}

\begin{proof}
Factoring the sum in~\eqref{eq:gauss-def} over the $d$ coordinates, we get
\[
  G(a/q,\ell)=\prod_{i=1}^{d}\Bigl(q^{-1}\,\mathfrak g(\ell_i)\Bigr),
  \qquad
  \mathfrak g(b)=\sum_{u\in\Z/q\Z}e\Bigl(\frac{au^2+bu}{q}\Bigr)\quad(b\in\Z).
\]
It therefore suffices to show that $\abs{\mathfrak g(b)}^2\le 2q$ for every
$b\in\Z$. Expanding the square and substituting $u=u'+h$, so that
$u^2-u'^2=h^2+2hu'$, we obtain
\[
  \abs{\mathfrak g(b)}^2
  =\sum_{u,u'\in\Z/q\Z}e\Bigl(\frac{a(u^2-u'^2)+b(u-u')}{q}\Bigr)
  =\sum_{h\in\Z/q\Z}e\Bigl(\frac{ah^2+bh}{q}\Bigr)
     \sum_{u'\in\Z/q\Z}e\Bigl(\frac{2ahu'}{q}\Bigr).
\]
The sum over $u'$ equals $q$ if $q$ divides $2ah$ and vanishes otherwise.
Since $\gcd(a,q)=1$, the condition $q\mid 2ah$ is equivalent to $q\mid 2h$,
which holds for at most two classes $h\in\Z/q\Z$. Hence
$\abs{\mathfrak g(b)}^2\le 2q$, and
$\abs{G(a/q,\ell)}\le(q^{-1}\sqrt{2q})^d=2^{d/2}q^{-d/2}$.
\end{proof}

The same frequency $\gamma\in\Q^d$ can occur with several denominators
in the circle method expansion. We call the least positive denominator
the \emph{order} of $\gamma$ and write
\[
  \ord(\gamma)=\min\{n\in\N:n\gamma\in\Z^d\}.
\]
The order depends only on the class of $\gamma$ in $\Q^d/\Z^d$, and we use
the same notation $\ord(\beta)$ for $\beta\in\Q^d/\Z^d$. For $q\in\N$ and
$\gamma\in\Q^d$ we have
\begin{equation}\label{eq:order-divides}
  q\gamma\in\Z^d\quad\Longleftrightarrow\quad\ord(\gamma)\mid q .
\end{equation}
Indeed, if $\ord(\gamma)\mid q$, then $q\gamma\in\Z^d$ by definition.
Conversely, if $q\gamma\in\Z^d$, write $q=k\ord(\gamma)+s$ with
integers $k\ge0$ and $0\le s<\ord(\gamma)$. Then $s\gamma\in\Z^d$,
so $s=0$ by the minimality of $\ord(\gamma)$. For each $n\in\N$ the set
$\{\beta\in\Q^d/\Z^d:\ord(\beta)=n\}$ is contained in
$n^{-1}\Z^d/\Z^d$ and is therefore finite. For $\beta\in\Q^d/\Z^d$ and
$z\in\Z^d$ the number $e(\beta\cdot z)$ is well defined.

Fix $D\in\N$ and $m\in\Z$. For $\beta\in\Q^d/\Z^d$ and $q\in\N$
with $\ord(\beta)\mid q$, any representative $\gamma\in\Q^d$ of
$\beta$ satisfies $q\gamma\in\Z^d$ by~\eqref{eq:order-divides}.
The class of $q\gamma$ modulo $q\Z^d$ is independent of the representative,
so we may write $G(a/q,q\beta)$ for $G(a/q,q\gamma)$.
Summing over all such denominators up to $D$, we define
$b_{D,m}:\Q^d/\Z^d\to\C$ by
\begin{equation}\label{eq:b}
  b_{D,m}(\beta)=\sum_{\substack{1\le q\le D\\ \ord(\beta)\mid q}}\;
     \sumstar_{a \bmod q} e\Bigl(-\frac{ma}{q}\Bigr)\,G(a/q,q\beta).
\end{equation}
Grouping the frequencies of each order $n\in\N$, we obtain the
arithmetic factor $W_{D,m,n}:\Z^d\to\C$ given by
\begin{equation}\label{eq:W}
  W_{D,m,n}(z)=\sum_{\substack{\beta\in\Q^d/\Z^d\\ \ord(\beta)=n}}
     b_{D,m}(\beta)\,e(\beta\cdot z),\qquad z\in\Z^d .
\end{equation}
The function $W_{D,m,n}$ is $n\Z^d$-periodic, because $n\beta\in\Z^d$ for
every $\beta$ in the sum. If $n>D$, then the sum in~\eqref{eq:b} is empty for
every $\beta$ of order $n$, and $W_{D,m,n}=0$.

\subsubsection*{Smoothed spheres}
We pair each arithmetic factor $W_{D,m,n}$ with a single smooth
approximation to the spherical measure $\sigma_r$. We first allow an
arbitrary smoothing width $S>0$. Fix a real-valued even function
$\chi\in C_c^\infty(\R^d)$ such that
\begin{equation}\label{eq:chi}
  0\le\chi\le1,\qquad
  \supp\chi\subset\bigl[-\tfrac1{100},\tfrac1{100}\bigr]^d,\qquad
  \chi(\xi)=1\ \text{ for }\ \xi\in\bigl[-\tfrac1{200},\tfrac1{200}\bigr]^d .
\end{equation}
The inverse Fourier transform
$\phi(u)=\int_{\R^d}\chi(\xi)e(u\cdot\xi)\,\dd\xi$ defines a real-valued
Schwartz function $\phi:\R^d\to\R$. For $S>0$ and $r>0$ we define
$\phi_S,P_{r,S}:\R^d\to\R$ by
\begin{equation}\label{eq:P}
  \phi_S(u)=S^{-d}\phi(u/S),\qquad
  P_{r,S}(u)=(\phi_S*\sigma_r)(u)=\int_{\R^d}\phi_S(u-\theta)\,\dd\sigma_r(\theta),
  \qquad u\in\R^d .
\end{equation}
The function $P_{r,S}$ is a Schwartz function on $\R^d$,
and by~\eqref{eq:sigma-scaling} its Fourier transform is
\begin{equation}\label{eq:P-hat}
  \widehat{P_{r,S}}(\xi)=\chi(S\xi)\,\widehat{\sigma_1}(r\xi),
  \qquad\xi\in\R^d .
\end{equation}

\subsubsection*{The model operators}
On the block $\Rad_R$, $R\in\D$, we keep the denominators $q\le D_R$
in~\eqref{eq:b}. All frequencies of order $n\in\N$ share the same
smoothing width $S_{n,R}$, even when they occur with different
denominators. We choose
\begin{equation}\label{eq:parameters}
  D_R=\lfloor R^{2/3}\rfloor,\qquad S_{n,R}=n\,R^{1/3}.
\end{equation}
For $1\le n\le D_R$ these parameters satisfy
\begin{equation}\label{eq:parameter-ranges}
  \tfrac12R^{2/3}\le D_R\le R^{2/3},\qquad
  n\le S_{n,R}\le R,\qquad S_{n,R}\ge n^{3/2}.
\end{equation}
The bounds for $D_R$ hold since $\lfloor t\rfloor\ge t/2$ for $t\ge1$. The
bounds for $S_{n,R}$ follow from $1\le R^{1/3}$ and from
$n\le D_R\le R^{2/3}$, which gives $nR^{1/3}\le R$ and
$R^{1/3}\ge n^{1/2}$.

Given $r\in\Rad_R$, we take $D=D_R$ and $m=r^2\in\N$ in~\eqref{eq:W}.
Since $W_{D_R,r^2,n}=0$ for $n>D_R$, the sum over orders in the
kernel $\K_r:\Z^d\to\C$ is finite. We set
\begin{equation}\label{eq:model}
  \K_r(z)=\kappa_d\sum_{n=1}^{D_R}W_{D_R,r^2,n}(z)\,P_{r,S_{n,R}}(z),
  \qquad z\in\Z^d,
  \qquad\text{where}\quad \kappa_d=\frac{\pi^{d/2}}{\Gamma(d/2)} .
\end{equation}
Each $W_{D_R,r^2,n}$ is bounded and each $P_{r,S_{n,R}}$ is a Schwartz
function. Thus $\K_r\in\ell^1(\Z^d)$, and for every $1\le u\le\infty$
we obtain a bounded convolution operator
$V_r:\ell^u(\Z^d)\to\ell^u(\Z^d)$ by setting
\begin{equation}\label{eq:V}
  V_rf(x)=(\K_r*f)(x)=\sum_{y\in\Z^d}\K_r(x-y)\,f(y),\qquad x\in\Z^d .
\end{equation}

\subsection{The four estimates}\label{subsec:four}

We use the next four propositions to estimate $B_r\gsharp{R}$,
$(B_r-V_r)\gflat{R}$, $V_rg$ and $V_r\gsharp{R}$, respectively,
in~\eqref{eq:four-intro}. In each proposition $C_d$ depends only on $d$.

\begin{proposition}\label{prop:large}
Let $g:\Z^d\to[0,\infty)$ be finitely supported, let $\lambda>0$, and let
$\gsharp{R}$ be defined by~\eqref{eq:trunc}. Then
\begin{equation}\label{eq:large}
  \#\Bigl\{x\in\Z^d:\sup_{R\in\D}\,\sup_{r\in\Rad_R}B_r\gsharp{R}(x)>\lambda\Bigr\}
  \le C_d\,\lambda^{-p_d}\norm{g}_{p_d}^{p_d} .
\end{equation}
\end{proposition}

\begin{proposition}\label{prop:approx}
For every $R\in\D$ and every $F\in\ell^2(\Z^d)$,
\begin{equation}\label{eq:approx}
  \norm[\Big]{\sup_{r\in\Rad_R}\abs{(B_r-V_r)F}}_{2}
  \le C_d\,R^{-\eta}\norm{F}_{2}.
\end{equation}
\end{proposition}

\begin{proposition}\label{prop:adjoint}
Let $E\subset\Z^d$ be a finite set. For every $h\in E$ let $r_h\in\Rad$ and
let $\varepsilon_h\in\C$ with $\abs{\varepsilon_h}\le1$. Then
\begin{equation}\label{eq:adjoint-model}
  \Bigl(\sum_{y\in\Z^d}\Bigl|\sum_{h\in E}\varepsilon_h\,\K_{r_h}(h-y)\Bigr|^{p'_d}\Bigr)^{1/p'_d}
  \le C_d\,\abs{E}^{1/p'_d} .
\end{equation}
\end{proposition}

\begin{proposition}\label{prop:column}
Let $R\in\D$, let $E\subset\Z^d$ be a finite set, and let $r_h\in\Rad_R$ for
every $h\in E$. Then, for every $y\in\Z^d$,
\begin{equation}\label{eq:column}
  \sum_{h\in E}\abs{\K_{r_h}(h-y)}\le C_d\,R^{4/3}.
\end{equation}
\end{proposition}

Proposition~\ref{prop:large} is proved in Section~\ref{sec:large},
Proposition~\ref{prop:approx} in Section~\ref{sec:approx},
Proposition~\ref{prop:column} in Section~\ref{sec:arithmetic}, and
Proposition~\ref{prop:adjoint} in Section~\ref{sec:adjoint}.

\subsection{Proof of the main theorem and its corollary}\label{subsec:proof-main}

We first deduce~\eqref{eq:main} from Propositions~\ref{prop:large}--\ref{prop:column}.
For Corollary~\ref{cor:adjoint}, we use~\eqref{eq:main} to bound
$\sum_{x\in E} A_*g(x)$ for every finite set $E\subset\Z^d$ and every
finitely supported $g:\Z^d\to[0,\infty)$ with $\norm{g}_{p_d}\le1$.

\begin{proof}[Proof of Theorem~\ref{thm:main}]
We use~\eqref{eq:A-vs-B} to pass to the averages $B_r$ and then estimate
each of the four terms in~\eqref{eq:four-intro} at the same level
$\lambda>0$.

To prove~\eqref{eq:main}, it suffices to show that there exists a
constant $C_d$ such that for every finitely supported
$g:\Z^d\to[0,\infty)$ and every $\lambda>0$,
\begin{equation}\label{eq:goal-B}
  \#\Bigl\{x\in\Z^d:\sup_{r\in\Rad}B_rg(x)>4\lambda\Bigr\}
  \le C_d\,\lambda^{-p_d}\norm{g}_{p_d}^{p_d} .
\end{equation}
Suppose that~\eqref{eq:goal-B} holds. First let $f:\Z^d\to\C$ be
finitely supported and fix $\lambda>0$. By~\eqref{eq:A-vs-B},
$A_*f(x)\le c_d^{-1}\sup_{r\in\Rad}B_r\abs{f}(x)$ for every $x\in\Z^d$.
Applying~\eqref{eq:goal-B} to $g=\abs{f}$ with $\lambda$ replaced by
$c_d\lambda/4$ gives
\begin{equation}\label{eq:main-finite}
  \#\{x\in\Z^d:A_*f(x)>\lambda\}
  \le\#\Bigl\{x:\sup_{r\in\Rad}B_r\abs{f}(x)>c_d\lambda\Bigr\}
  \le C_d\Bigl(\frac{4}{c_d}\Bigr)^{p_d}\lambda^{-p_d}\norm{f}_{p_d}^{p_d} .
\end{equation}
Now let $f\in\ell^{p_d}(\Z^d)$ be arbitrary and put
$f_j=f\,\ind_{[-j,j]^d}$ for $j\in\N$. For fixed $m\in\N$ and $x\in\Z^d$
the sequence $A_m\abs{f_j}(x)$ is nondecreasing in $j$ and equals
$A_m\abs{f}(x)$ for all large $j$. Hence
\[
  \sup_{j\in\N}A_*f_j(x)=\sup_{m\in\N}\,\sup_{j\in\N}A_m\abs{f_j}(x)=A_*f(x),
\]
so the sets $\{x:A_*f_j(x)>\lambda\}$ increase to
$\{x:A_*f(x)>\lambda\}$. Applying~\eqref{eq:main-finite} to $f_j$
and using monotone convergence for $\abs{f_j}^{p_d}$, we obtain
\begin{align*}
  \#\{x:A_*f(x)>\lambda\}
  &=\lim_{j\to\infty}\#\{x:A_*f_j(x)>\lambda\}\\
  &\le C_d\Bigl(\frac{4}{c_d}\Bigr)^{p_d}\lambda^{-p_d}
       \lim_{j\to\infty}\norm{f_j}_{p_d}^{p_d}
  = C_d\Bigl(\frac{4}{c_d}\Bigr)^{p_d}\lambda^{-p_d}\norm{f}_{p_d}^{p_d} ,
\end{align*}
which is~\eqref{eq:main}.

We now prove~\eqref{eq:goal-B}. Fix a finitely supported function
$g:\Z^d\to[0,\infty)$ and $\lambda>0$. For $R\in\D$ and $r\in\Rad_R$,
the identities
$g=\gflat{R}+\gsharp{R}$ and
$V_r\gflat{R}=V_rg-V_r\gsharp{R}$ give
\begin{equation}\label{eq:four}
  B_rg=B_r\gsharp{R}+(B_r-V_r)\gflat{R}+V_rg-V_r\gsharp{R} .
\end{equation}
We define the four sets
\begin{align*}
  \Omega_1&=\Bigl\{x\in\Z^d:\sup_{R\in\D}\,\sup_{r\in\Rad_R}
              B_r\gsharp{R}(x)>\lambda\Bigr\},\\
  \Omega_2&=\Bigl\{x\in\Z^d:\sup_{R\in\D}\,\sup_{r\in\Rad_R}
              \abs{(B_r-V_r)\gflat{R}(x)}>\lambda\Bigr\},\\
  \Omega_3&=\Bigl\{x\in\Z^d:\sup_{r\in\Rad}\abs{V_rg(x)}>\lambda\Bigr\},\\
  \Omega_4&=\Bigl\{x\in\Z^d:\sup_{R\in\D}\,\sup_{r\in\Rad_R}
              \abs{V_r\gsharp{R}(x)}>\lambda\Bigr\}.
\end{align*}
If $x\notin\Omega_1\cup\Omega_2\cup\Omega_3\cup\Omega_4$, then~\eqref{eq:four}
gives $B_rg(x)\le4\lambda$ for every $r\in\Rad$. Therefore
\begin{equation}\label{eq:union}
  \Bigl\{x\in\Z^d:\sup_{r\in\Rad}B_rg(x)>4\lambda\Bigr\}
  \subset\Omega_1\cup\Omega_2\cup\Omega_3\cup\Omega_4 ,
\end{equation}
and~\eqref{eq:goal-B} will follow once we have shown that
\begin{equation}\label{eq:Omega-goal}
  \abs{\Omega_i}\le C_d\,\lambda^{-p_d}\norm{g}_{p_d}^{p_d}
  \qquad\text{for } i=1,2,3,4 .
\end{equation}

For $\Omega_1$, the bound~\eqref{eq:Omega-goal} follows directly from
Proposition~\ref{prop:large}.
To estimate $\abs{\Omega_2}$, we apply Chebyshev's inequality at each
scale $R\in\D$. Since $\gflat{R}$ is finitely supported, we can apply
Proposition~\ref{prop:approx} to obtain
\[
  \#\Bigl\{x:\sup_{r\in\Rad_R}\abs{(B_r-V_r)\gflat{R}(x)}>\lambda\Bigr\}
  \le\lambda^{-2}\norm[\Big]{\sup_{r\in\Rad_R}\abs{(B_r-V_r)\gflat{R}}}_2^2
  \le C_d\,\lambda^{-2}R^{-2\eta}\norm{\gflat{R}}_2^2 .
\]
Summing over $R\in\D$ and inserting the definition~\eqref{eq:trunc} of
$\gflat{R}$, we obtain
\begin{equation}\label{eq:Omega2-sum}
  \abs{\Omega_2}
  \le C_d\,\lambda^{-2}\sum_{R\in\D}R^{-2\eta}
        \sum_{\substack{y\in\Z^d\\ g(y)\le\lambda R^\alpha}}g(y)^2
  = C_d\,\lambda^{-2}\sum_{\substack{y\in\Z^d\\ g(y)>0}}g(y)^2
        \sum_{\substack{R\in\D\\ R\ge(g(y)/\lambda)^{1/\alpha}}}R^{-2\eta} .
\end{equation}
For $y\in\Z^d$ with $g(y)>0$, the sum over $R$ in~\eqref{eq:Omega2-sum}
is geometric with ratio $2^{-2\eta}<1$ and first term at most
$(g(y)/\lambda)^{-2\eta/\alpha}$. By~\eqref{eq:exponent-identities},
\[
  \sum_{\substack{R\in\D\\ R\ge(g(y)/\lambda)^{1/\alpha}}}R^{-2\eta}
  \le\frac{1}{1-2^{-2\eta}}\Bigl(\frac{g(y)}{\lambda}\Bigr)^{-2\eta/\alpha}
  =\frac{1}{1-2^{-2\eta}}\Bigl(\frac{g(y)}{\lambda}\Bigr)^{p_d-2}.
\]
Using this bound for the sum over $R$ in~\eqref{eq:Omega2-sum}, we get
\[
  \abs{\Omega_2}\le C_d\,\lambda^{-2}
     \sum_{\substack{y\in\Z^d\\ g(y)>0}}g(y)^2
     \Bigl(\frac{g(y)}{\lambda}\Bigr)^{p_d-2}
  = C_d\,\lambda^{-p_d}\norm{g}_{p_d}^{p_d} ,
\]
which is~\eqref{eq:Omega-goal} for $i=2$.

Since $V_r$ acts on the same function $g$ for every $r\in\Rad$ in the
definition of $\Omega_3$, we can estimate $\abs{\Omega_3}$ by duality
using Proposition~\ref{prop:adjoint}. Let $E\subset\Omega_3$ be a finite nonempty
set. For every $h\in E$ we choose
a radius $r_h\in\Rad$ with $\abs{V_{r_h}g(h)}>\lambda$, and a number
$\varepsilon_h\in\C$ with $\abs{\varepsilon_h}=1$ and $\varepsilon_hV_{r_h}g(h)=\abs{V_{r_h}g(h)}$. By the
definition~\eqref{eq:V} of $V_r$, H\"older's inequality with the exponents
$p_d$ and $p'_d$, and Proposition~\ref{prop:adjoint},
\begin{align*}
  \lambda\abs{E}<\sum_{h\in E}\varepsilon_hV_{r_h}g(h)
  &=\sum_{y\in\Z^d}g(y)\sum_{h\in E}\varepsilon_h\,\K_{r_h}(h-y)\\
  &\le\norm{g}_{p_d}\,
     \Bigl(\sum_{y\in\Z^d}\Bigl|\sum_{h\in E}\varepsilon_h\,\K_{r_h}(h-y)\Bigr|^{p'_d}\Bigr)^{1/p'_d}
  \le C_d\norm{g}_{p_d}\abs{E}^{1/p'_d} .
\end{align*}
Dividing by $\lambda\abs{E}^{1/p'_d}$ gives
$\abs{E}^{1/p_d}\le C_d\lambda^{-1}\norm{g}_{p_d}$.
Thus $\abs{E}\le C_d^{\,p_d}\lambda^{-p_d}\norm{g}_{p_d}^{p_d}$ for
every finite $E\subset\Omega_3$, proving~\eqref{eq:Omega-goal} for $i=3$.

In $\Omega_4$, the function $\gsharp{R}$ varies with $R$. We therefore
group the centres by scale and apply Proposition~\ref{prop:column}
separately for each $R\in\D$.
Let $E\subset\Omega_4$ be a finite nonempty set. For every $h\in E$ we choose
a scale $R_h\in\D$ and a radius $r_h\in\Rad_{R_h}$ with
$\abs{V_{r_h}\gsharp{R_h}(h)}>\lambda$. For $R\in\D$ let
$E_R=\{h\in E:R_h=R\}$. For each $y\in\Z^d$ with $g(y)>0$, the condition
$g(y)>\lambda R^\alpha$ restricts $R$ to the range
$R<(g(y)/\lambda)^{1/\alpha}$, complementary to that
in~\eqref{eq:Omega2-sum}. Thus by~\eqref{eq:V} and~\eqref{eq:trunc},
\[
  \lambda\abs{E}
  <\sum_{h\in E}\sum_{y\in\Z^d}\abs{\K_{r_h}(h-y)}\,g(y)\,
        \ind_{\{g(y)>\lambda R_h^\alpha\}}
  =\sum_{\substack{y\in\Z^d\\ g(y)>0}}g(y)
     \sum_{\substack{R\in\D\\ R<(g(y)/\lambda)^{1/\alpha}}}\;
     \sum_{h\in E_R}\abs{\K_{r_h}(h-y)} .
\]
For each $R\in\D$ and $y\in\Z^d$, Proposition~\ref{prop:column} gives
$\sum_{h\in E_R}\abs{\K_{r_h}(h-y)}\le C_dR^{4/3}$.
For $R<(g(y)/\lambda)^{1/\alpha}$ we have
$R^{4/3}\le(g(y)/\lambda)^{4/(3\alpha)}$.
Summing in decreasing order of $R$ gives a geometric sum with ratio
$2^{-4/3}$. Since $4/(3\alpha)=p_d-1$ by~\eqref{eq:exponent-identities},
we obtain
\begin{align*}
  \lambda\abs{E}
  &\le C_d\sum_{\substack{y\in\Z^d\\ g(y)>0}}g(y)
     \sum_{\substack{R\in\D\\ R<(g(y)/\lambda)^{1/\alpha}}}R^{4/3}\\
  &\le\frac{C_d}{1-2^{-4/3}}\sum_{y\in\Z^d}g(y)
     \Bigl(\frac{g(y)}{\lambda}\Bigr)^{p_d-1}
  =\frac{C_d}{1-2^{-4/3}}\,\lambda^{1-p_d}\norm{g}_{p_d}^{p_d} .
\end{align*}
Dividing by $\lambda$ and taking the supremum over all finite subsets
$E\subset\Omega_4$, we obtain~\eqref{eq:Omega-goal} for $i=4$.

Combining~\eqref{eq:union} with~\eqref{eq:Omega-goal} for $i=1,2,3,4$, we get
\[
  \#\Bigl\{x\in\Z^d:\sup_{r\in\Rad}B_rg(x)>4\lambda\Bigr\}
  \le\sum_{i=1}^{4}\abs{\Omega_i}\le 4C_d\,\lambda^{-p_d}\norm{g}_{p_d}^{p_d} .
\]
This proves~\eqref{eq:goal-B} and hence~\eqref{eq:main} by the reduction
to finitely supported functions.
\end{proof}

\begin{proof}[Proof of Corollary~\ref{cor:adjoint}]
Let $E\subset\Z^d$ be finite and nonempty, and let $m_x\in\N$ for $x\in E$.
Since $K_E$ is nonnegative and finitely supported, and since $p'_d=d/2$ is the
exponent conjugate to $p_d$,
\[
  \norm{K_E}_{p'_d}=\sup\Bigl\{\sum_{y\in\Z^d}g(y)K_E(y)\;:\;
     g:\Z^d\to[0,\infty)\ \text{finitely supported},\ \norm{g}_{p_d}\le1\Bigr\}.
\]
Fix such a function $g$. By the definitions of $K_E$ and of $A_m$,
\[
  \sum_{y\in\Z^d}g(y)K_E(y)=\sum_{x\in E}A_{m_x}g(x)\le\sum_{x\in E}A_*g(x)
  =\int_0^\infty\#\{x\in E:A_*g(x)>t\}\,\dd t .
\]
For $t>0$ the cardinality of $\{x\in E:A_*g(x)>t\}$ is at most $\abs{E}$
and, by Theorem~\ref{thm:main} and $\norm{g}_{p_d}\le1$, at most
$C_dt^{-p_d}$. Splitting the integral at $t_0=\abs{E}^{-1/p_d}$ gives
\[
  \int_0^\infty\min\{\abs{E},C_dt^{-p_d}\}\,\dd t
  \le\abs{E}\,t_0+C_d\,\frac{t_0^{1-p_d}}{p_d-1}
  =\Bigl(1+\frac{C_d}{p_d-1}\Bigr)\abs{E}^{1-1/p_d},
\]
where $1-1/p_d=1/p'_d=2/d$. Taking the supremum over $g$ with
$\norm{g}_{p_d}\le1$ in the dual formula for $\norm{K_E}_{p'_d}$
proves~\eqref{eq:adjoint}.
\end{proof}

\begin{remark}\label{rem:converse}
Conversely, the estimate~\eqref{eq:adjoint} for all finite sets $E$ and all
choices of $(m_x)_{x\in E}$ implies Theorem~\ref{thm:main}. Indeed, let
$f\in\ell^{p_d}(\Z^d)$, $\lambda>0$, and let $E$ be a nonempty finite subset of
$\{x:A_*f(x)>\lambda\}$. Choosing $m_x\in\N$ with
$A_{m_x}\abs{f}(x)>\lambda$ for every $x\in E$, we obtain from H\"older's
inequality and~\eqref{eq:adjoint} that
\[
  \lambda\abs{E}<\sum_{x\in E}A_{m_x}\abs{f}(x)
  =\sum_{y\in\Z^d}\abs{f(y)}K_E(y)
  \le\norm{f}_{p_d}\norm{K_E}_{p'_d}\le C_d\norm{f}_{p_d}\abs{E}^{1/p'_d},
\]
and hence $\abs{E}\le C_d^{\,p_d}\lambda^{-p_d}\norm{f}_{p_d}^{p_d}$.
Taking the supremum over finite subsets of $\{x:A_*f(x)>\lambda\}$
gives~\eqref{eq:main}.
\end{remark}

\begin{remark}\label{rem:parameters}
The approximation error in Proposition~\ref{prop:approx} and the column
sum in Proposition~\ref{prop:column} impose competing conditions on
the widths $S_{n,R}$ in~\eqref{eq:parameters}.
Suppose that, for a given scale $R\in\D$, the definition~\eqref{eq:model} is
modified by replacing $D_R$ with an arbitrary integer $D\in[1,R]$ and the
widths $S_{n,R}$ with arbitrary real numbers $S_n\in[n,R]$, $1\le n\le D$.
The proofs of Propositions~\ref{prop:approx} and~\ref{prop:column} in
Sections~\ref{sec:approx} and~\ref{sec:arithmetic} then give the expressions
\begin{equation}\label{eq:general-widths}
  C_d\Bigl[D^{-\frac{d-4}{2}}+R^{-\frac{d-2}{2}}\Bigl(D\log(2D)
      +\sum_{n=1}^{D}\Bigl(\frac{S_n}{n}\Bigr)^{\frac{d-2}{2}}\Bigr)\Bigr]
  \qquad\text{and}\qquad
  C_d\,R\sum_{n=1}^{D}\frac{n}{S_n}
\end{equation}
in place of the factor $C_dR^{-\eta}$ in~\eqref{eq:approx} and of the
right-hand side $C_dR^{4/3}$ of~\eqref{eq:column}, respectively.
Increasing $S_n$ increases the bound for the approximation error
and decreases the bound for the column sum. In the proof of
Theorem~\ref{thm:main}, we use a coefficient bounded by $C_dR^{-\eta}$
in~\eqref{eq:approx} to estimate $\abs{\Omega_2}$ and a column sum bounded
by $C_dR^{4/3}$ in~\eqref{eq:column} to estimate $\abs{\Omega_4}$.
For the expressions in~\eqref{eq:general-widths} to satisfy these
requirements, the ratios $u_n=S_n/n$, $1\le n\le D$, and the upper
limit $D$ must satisfy
\[
  \sum_{n=1}^{D}u_n^{\frac{d-2}{2}}\le C_d\,R^{\frac{d-2}{2}-\eta}
     =C_d\,R^{\frac{d+2}{6}},
  \qquad
  \sum_{n=1}^{D}u_n^{-1}\le C_d\,R^{1/3},
  \qquad
  D^{-\frac{d-4}{2}}\le C_d\,R^{-\frac{d-4}{3}} .
\]
The condition $D^{-(d-4)/2}\le C_dR^{-(d-4)/3}$ says that
$D\ge c_dR^{2/3}$. On the other hand,
H\"older's inequality with the exponents $p'_d=\tfrac d2$ and $p_d=\tfrac{d}{d-2}$,
applied to
$1=\bigl(u_n^{(d-2)/2}\bigr)^{2/d}\bigl(u_n^{-1}\bigr)^{(d-2)/d}$, gives
\[
  D^{\frac d2}\le\Bigl(\sum_{n=1}^{D}u_n^{\frac{d-2}{2}}\Bigr)
     \Bigl(\sum_{n=1}^{D}u_n^{-1}\Bigr)^{\frac{d-2}{2}}
  \le C_d\,R^{\frac{d+2}{6}+\frac{d-2}{6}}=C_d\,R^{\frac d3},
\]
so that $D\le C_dR^{2/3}$. Thus $D$ must be comparable to $R^{2/3}$.
For $D$ of this size, $D^{d/2}$ and $R^{d/3}$ are comparable.
Equality in H\"older's inequality holds when $u_1=\cdots=u_D$.
For a common value $u$, the bounds on $Du^{(d-2)/2}$ and $D/u$
give $c_dR^{1/3}\le u\le C_dR^{1/3}$. This explains the choice
$S_{n,R}=nR^{1/3}$ in~\eqref{eq:parameters}.
\end{remark}

\section{Large values of \texorpdfstring{$g$}{g} and incidences on spheres}\label{sec:large}

To prove Proposition~\ref{prop:large}, we show that whenever
$B_r\gsharp{R}(x)>\lambda$ with $r\in\Rad_R$, at most
$\lceil R^{(d-2)/3}\rceil$ summands of $B_r\gsharp{R}(x)$ suffice
to exceed $2^{2-d}\lambda$ in total. In Section~\ref{subsec:selection} we use
this observation to reduce the estimate for the level set to an
$\ell^{p'_d}$ bound for the weighted sum of the indicators of the
selected sets (Proposition~\ref{prop:selection}).

\subsection{Reduction to an estimate for selected points}\label{subsec:selection}

The estimate below applies to any choice of points on each sphere
subject to a bound on their number.
\begin{proposition}\label{prop:selection}
Let $E\subset\Z^d$ be finite. For each $x\in E$ fix $r_x\in\Rad$ and let
$R_x\in\D$ be the unique scale with $r_x\in\Rad_{R_x}$. Write
\[
  \Gamma_x=\{y\in\Z^d:\abs{x-y}=r_x\}
\]
for the lattice points on the sphere of radius $r_x$ centred at $x$.
For each $x\in E$ choose $Y_x\subset\Gamma_x$ with
\begin{equation}\label{eq:selection-size}
  \abs{Y_x}\le 2R_x^{(d-2)/3}.
\end{equation}
Then
\begin{equation}\label{eq:selection}
  \norm[\Big]{\sum_{x\in E}r_x^{2-d}\,\ind_{Y_x}}_{p'_d}
  \le C_d\,\abs{E}^{1/p'_d} .
\end{equation}
\end{proposition}

Since Proposition~\ref{prop:selection} holds for every choice of
$Y_x\subset\Gamma_x$ satisfying~\eqref{eq:selection-size}, we may choose
$Y_x$ entirely from the points where $g(y)>\lambda R_x^\alpha$
in the proof of Proposition~\ref{prop:large}.

\begin{proof}[Proof of Proposition~\ref{prop:large}, assuming
Proposition~\ref{prop:selection}]
Let $g:\Z^d\to[0,\infty)$ be finitely supported, let $\lambda>0$, and let
\[
  \Omega_1=\Bigl\{x\in\Z^d:\sup_{R\in\D}\,\sup_{r\in\Rad_R}
     B_r\gsharp{R}(x)>\lambda\Bigr\}.
\]
We must show that $\abs{\Omega_1}\le C_d\lambda^{-p_d}\norm{g}_{p_d}^{p_d}$. Let
$E\subset\Omega_1$ be a finite nonempty set. It suffices to prove that
\begin{equation}\label{eq:large-goal}
  2^{2-d}\lambda\,\abs{E}\le C_d\norm{g}_{p_d}\,\abs{E}^{1/p'_d},
\end{equation}
because~\eqref{eq:large-goal} and $1-1/p'_d=1/p_d$ give
$\abs{E}\le(2^{d-2}C_d)^{p_d}\lambda^{-p_d}\norm{g}_{p_d}^{p_d}$ for every finite subset
$E$ of $\Omega_1$.

To apply Proposition~\ref{prop:selection}, we choose for each $x\in E$
a scale $R_x\in\D$ and a radius
$r_x\in\Rad_{R_x}$ such that $B_{r_x}\gsharp{R_x}(x)>\lambda$. With
$\Gamma_x=\{y\in\Z^d:\abs{x-y}=r_x\}$ as in
Proposition~\ref{prop:selection}, the definitions~\eqref{eq:B}
and~\eqref{eq:trunc} give
\begin{equation}\label{eq:large-sum}
  B_{r_x}\gsharp{R_x}(x)=r_x^{2-d}\sum_{y\in\Gamma_x^{\sharp}}g(y)>\lambda,
  \qquad\text{where}\quad
  \Gamma_x^{\sharp}=\bigl\{y\in\Gamma_x:g(y)>\lambda R_x^{\alpha}\bigr\}.
\end{equation}
Let $s_x=\lceil R_x^{(d-2)/3}\rceil\in\N$. If
$\abs{\Gamma_x^\sharp}\le s_x$, we put $Y_x=\Gamma_x^\sharp$. If
$\abs{\Gamma_x^\sharp}>s_x$, we let $Y_x$ be an arbitrary subset of
$\Gamma_x^\sharp$ with exactly $s_x$ elements. In both cases
$Y_x\subset\Gamma_x$ and, since $R_x\ge1$,
\[
  \abs{Y_x}\le s_x\le R_x^{(d-2)/3}+1\le2R_x^{(d-2)/3},
\]
so that the hypothesis~\eqref{eq:selection-size} of
Proposition~\ref{prop:selection} holds.

We now estimate the contribution of $Y_x$ to~\eqref{eq:large-sum}.
We claim that for every $x\in E$,
\begin{equation}\label{eq:selected-mass}
  r_x^{2-d}\sum_{y\in Y_x}g(y)>2^{2-d}\lambda .
\end{equation}
If $Y_x=\Gamma_x^\sharp$, this follows from~\eqref{eq:large-sum}. Otherwise
$\abs{Y_x}=s_x\ge R_x^{(d-2)/3}$, every $y\in Y_x$ satisfies
$g(y)>\lambda R_x^{\alpha}$, and $r_x<2R_x$ gives
$r_x^{2-d}>2^{2-d}R_x^{2-d}$. Since $\alpha=2(d-2)/3$, we get
\[
  r_x^{2-d}\sum_{y\in Y_x}g(y)
  >2^{2-d}R_x^{2-d}\cdot R_x^{(d-2)/3}\cdot\lambda R_x^{2(d-2)/3}
  =2^{2-d}\lambda .
\]

Summing~\eqref{eq:selected-mass} over $x\in E$, interchanging the two sums,
and applying H\"older's inequality and Proposition~\ref{prop:selection}, we
obtain
\begin{align*}
  2^{2-d}\lambda\,\abs{E}
  <\sum_{x\in E}r_x^{2-d}\sum_{y\in Y_x}g(y)
  &=\sum_{y\in\Z^d}g(y)\sum_{x\in E}r_x^{2-d}\,\ind_{Y_x}(y)\\
  &\le\norm{g}_{p_d}\,\norm[\Big]{\sum_{x\in E}r_x^{2-d}\,\ind_{Y_x}}_{p'_d}
  \le C_d\norm{g}_{p_d}\,\abs{E}^{1/p'_d} .
\end{align*}
This is~\eqref{eq:large-goal}.
\end{proof}

\subsection{Decomposition according to the overlap of the spheres}\label{subsec:selection-strategy}

Fix a finite set $E\subset\Z^d$. For each $x\in E$ fix the radius
$r_x\in\Rad$, its dyadic scale $R_x$, and a subset $Y_x$ of the sphere
$\Gamma_x$ as in Proposition~\ref{prop:selection}. To measure the
overlap of the spheres at each scale $R\in\D$, we define
\begin{equation}\label{eq:KR}
  E_R=\{x\in E:R_x=R\},\qquad
  K_R(y)=\sum_{x\in E_R}r_x^{2-d}\,\ind_{\Gamma_x}(y)\quad(y\in\Z^d).
\end{equation}
Thus $K_R(y)$ counts all spheres of scale $R$ through $y$, with
weight $r_x^{2-d}$ for the sphere centred at $x$. The sets $E_R$ are
disjoint and cover $E$, so only finitely many are nonempty.
Let $L=L_d\ge1$ be the constant in Lemma~\ref{lem:highmass}.
At points $y$ where $K_R(y)>LR^{4/3}$ we bound $\ind_{Y_x}(y)$ by
$\ind_{\Gamma_x}(y)$ for each $x\in E_R$. At the other points we keep
$\ind_{Y_x}(y)$. Thus, pointwise on $\Z^d$,
\begin{equation}\label{eq:selection-split}
  \sum_{x\in E}r_x^{2-d}\,\ind_{Y_x}
  \;\le\;\sum_{R\in\D}J_R^{\mathrm{high}}+\sum_{R\in\D}J_R^{\mathrm{low}},
\end{equation}
where, for $R\in\D$ and $y\in\Z^d$,
\begin{equation}\label{eq:J-def}
  J_R^{\mathrm{high}}(y)=K_R(y)\,\ind_{\{K_R(y)>LR^{4/3}\}},\qquad
  J_R^{\mathrm{low}}(y)=\ind_{\{K_R(y)\le LR^{4/3}\}}
       \sum_{x\in E_R}r_x^{2-d}\,\ind_{Y_x}(y).
\end{equation}
By the triangle inequality in $\ell^{p'_d}(\Z^d)$, it suffices
for~\eqref{eq:selection} to prove
\begin{equation}\label{eq:selection-two}
  \norm[\Big]{\sum_{R\in\D}J_R^{\mathrm{high}}}_{p'_d}^{p'_d}\le C_d\,\abs{E},
  \qquad
  \norm[\Big]{\sum_{R\in\D}J_R^{\mathrm{low}}}_{p'_d}^{p'_d}\le C_d\,\abs{E}.
\end{equation}
We apply Lemma~\ref{lem:telescope} separately to $J_R^{\mathrm{low}}$
and $J_R^{\mathrm{high}}$. For $J_R^{\mathrm{low}}$, the definition
gives $\norm{J_R^{\mathrm{low}}}_\infty\le LR^{4/3}$, and
\eqref{eq:selection-size} gives
$\norm{J_R^{\mathrm{low}}}_1\le2R^{-\alpha}\abs{E_R}$.
For $J_R^{\mathrm{high}}$ we have only the pointwise bound $5^dR^2$,
but we will prove that
$\norm{J_R^{\mathrm{high}}}_1\le C_dR^{2-d}\abs{E_R}$
(Lemma~\ref{lem:highmass}) by counting incidences between points and
spheres (Lemma~\ref{lem:incidence}). We prove the three lemmas in
Sections~\ref{subsec:incidence}--\ref{subsec:telescope} and combine
them in Section~\ref{subsec:selection-proof} to prove
Proposition~\ref{prop:selection}.

\subsection{An incidence bound for points and spheres}\label{subsec:incidence}

We count incidences by fixing three points on a sphere and estimating
the number of possible centres in a given cube.
\begin{lemma}\label{lem:incidence}
Let $\rho\ge1$ be a real number and let $X\subset\Z^d$ be a finite set which
is contained in a cube $c+[0,\rho]^d$ for some $c\in\R^d$. For every $x\in X$
let $r_x\in(0,\infty)$, and let $Y\subset\Z^d$ be a finite set. Then
\begin{equation}\label{eq:incidence}
  \sum_{x\in X}\#\{y\in Y:\abs{x-y}=r_x\}
  \le 2\abs{X}+2\,(\rho+1)^{(d-2)/3}\,\abs{X}^{2/3}\,\abs{Y} .
\end{equation}
\end{lemma}

\begin{proof}
For $x\in X$ let $\mu_x=\#\{y\in Y:\abs{x-y}=r_x\}$. We count the set
\[
  \mathcal T=\bigl\{(x,y_1,y_2,y_3)\in X\times Y^3:\ y_1,y_2,y_3
     \text{ pairwise distinct},\ \abs{x-y_i}=r_x\text{ for } i=1,2,3\bigr\}
\]
in two ways.

For fixed $x\in X$ the number of triples $(y_1,y_2,y_3)$ with
$(x,y_1,y_2,y_3)\in\mathcal T$ is $\mu_x(\mu_x-1)(\mu_x-2)$. If $\mu_x\ge3$,
then $(1-1/\mu_x)(1-2/\mu_x)\ge\tfrac23\cdot\tfrac13$, so that
\begin{equation}\label{eq:triples-lower}
  \abs{\mathcal T}=\sum_{x\in X}\mu_x(\mu_x-1)(\mu_x-2)
  \ge\frac29\sum_{\substack{x\in X\\ \mu_x\ge3}}\mu_x^3 .
\end{equation}

For an upper bound on $\abs{\mathcal T}$, we fix pairwise distinct
$y_1,y_2,y_3\in Y$ and count the possible centres $x\in X$. Suppose that
at least one such $x$ satisfies $(x,y_1,y_2,y_3)\in\mathcal T$.
A line meets a sphere in at most two points, so $y_1,y_2,y_3$ are
not collinear, and the vectors
$v_2=y_2-y_1$ and $v_3=y_3-y_1$ are linearly independent. Every $x\in\R^d$
with $\abs{x-y_1}=\abs{x-y_2}=\abs{x-y_3}$ satisfies
$\abs{x-y_i}^2-\abs{x-y_1}^2=0$ for $i=2,3$, that is,
\begin{equation}\label{eq:two-equations}
  2\,x\cdot v_i=\abs{y_i}^2-\abs{y_1}^2,\qquad i=2,3 .
\end{equation}
The $2\times d$ matrix with rows $v_2$ and $v_3$ has rank two, so there are
indices $1\le j<k\le d$ for which the $2\times2$ minor formed by the columns
$j$ and $k$ is nonzero. For a solution $x$ of~\eqref{eq:two-equations}, the
coordinates $(x_j,x_k)$ are then uniquely determined by the remaining $d-2$
coordinates of $x$. Each coordinate of a point of
$X\subset\Z^d\cap(c+[0,\rho]^d)$ takes at most $\rho+1$ values. Hence at most
$(\rho+1)^{d-2}$ points $x\in X$ satisfy~\eqref{eq:two-equations}, and
\begin{equation}\label{eq:triples-upper}
  \abs{\mathcal T}\le(\rho+1)^{d-2}\,\abs{Y}^3 .
\end{equation}

Comparing~\eqref{eq:triples-lower} and~\eqref{eq:triples-upper}, we obtain
$\sum_{x\in X,\ \mu_x\ge3}\mu_x^3\le\tfrac92(\rho+1)^{d-2}\abs{Y}^3$.
H\"older's inequality with the exponents $\tfrac32$ and $3$ gives
\[
  \sum_{\substack{x\in X\\ \mu_x\ge3}}\mu_x
  \le\abs{X}^{2/3}\Bigl(\sum_{\substack{x\in X\\ \mu_x\ge3}}\mu_x^3\Bigr)^{1/3}
  \le\bigl(\tfrac92\bigr)^{1/3}(\rho+1)^{(d-2)/3}\,\abs{X}^{2/3}\,\abs{Y} .
\]
Since $(9/2)^{1/3}\le2$ and
$\sum_{x\in X,\ \mu_x\le2}\mu_x\le2\abs{X}$, this
proves~\eqref{eq:incidence}.
\end{proof}

\subsection{The mass on points of high multiplicity}\label{subsec:highmass}

We now use the incidence estimate to bound the total weight of the
spheres at points where their weighted multiplicity exceeds $LR^{4/3}$.
\begin{lemma}\label{lem:highmass}
There exist constants $L=L_d\ge1$ and $C_d<\infty$ with the following
property. For any $R\in\D$, finite set $X\subset\Z^d$ and choice of
radii $r_x\in\Rad_R$, $x\in X$, define $K:\Z^d\to[0,\infty)$ by
\[
  K(y)=\sum_{x\in X}r_x^{2-d}\,\ind_{\{\abs{x-y}=r_x\}},\qquad y\in\Z^d .
\]
Then
\begin{align}
  K(y)&\le 5^d\,R^2\qquad\text{for every } y\in\Z^d,
     \label{eq:K-sup}\\
  \sum_{\substack{y\in\Z^d\\ K(y)>LR^{4/3}}}K(y)
     &\le C_d\,R^{2-d}\,\abs{X} .\label{eq:highmass}
\end{align}
\end{lemma}

The total mass of $K$ is
$\sum_{y}K(y)=\sum_{x\in X}r_x^{2-d}N_d(r_x^2)$, which by~\eqref{eq:reps}
is comparable to $\abs{X}$. Thus~\eqref{eq:highmass} states that the set
$\{K>LR^{4/3}\}$ carries at most a fraction $C_dR^{2-d}$ of the mass of $K$.

\begin{proof}
Since $R\le r_x<2R$ for every $x\in X$, the weights satisfy
\begin{equation}\label{eq:weights}
  (2R)^{2-d}<r_x^{2-d}\le R^{2-d}\qquad(x\in X).
\end{equation}

For fixed $y\in\Z^d$, every $x\in X$ with $\abs{x-y}=r_x$ lies in
$y+[-2R,2R]^d$, and this cube contains $(4R+1)^d\le(5R)^d$ lattice points.
By~\eqref{eq:weights}, $K(y)\le R^{2-d}(5R)^d=5^dR^2$,
which proves~\eqref{eq:K-sup}.

To prove~\eqref{eq:highmass}, we partition $\R^d$ into the cubes
$Q_k=Rk+[0,R)^d$, $k\in\Z^d$. To apply Lemma~\ref{lem:incidence}
on $Q_k$, we restrict the centres to the larger cube
$Q_k^*=Rk+[-2R,3R)^d$. For $k\in\Z^d$ let
\[
  X_k=X\cap Q_k^*,\qquad
  Y_k=\bigl\{y\in Q_k\cap\Z^d:K(y)>LR^{4/3}\bigr\},
\]
where $L\ge1$ will be chosen below. If $y\in Q_k$ and $x\in X$ satisfy
$\abs{x-y}=r_x<2R$, then $x\in Q_k^*$. Thus only centres in $X_k$
contribute to $K(y)$ on $Q_k\cap\Z^d$. Writing
\[
  I_k=\sum_{x\in X_k}\#\{y\in Y_k:\abs{x-y}=r_x\}
\]
for the number of incidences, we obtain from~\eqref{eq:weights}
\begin{equation}\label{eq:mass-vs-incidences}
  (2R)^{2-d}\,I_k\le\sum_{y\in Y_k}K(y)\le R^{2-d}\,I_k .
\end{equation}

We show that $I_k\le4\abs{X_k}$ for every $k\in\Z^d$ if $L$ is
sufficiently large. Indeed, since $K(y)>LR^{4/3}$ on $Y_k$,
the upper bound for $\sum_{y\in Y_k}K(y)$ in~\eqref{eq:mass-vs-incidences}
gives
\begin{equation}\label{eq:I-lower}
  I_k\ge R^{d-2}\sum_{y\in Y_k}K(y)\ge L\,R^{d-2/3}\,\abs{Y_k}.
\end{equation}
The set $X_k$ is contained in a cube of side length $5R$, and
$\abs{X_k}\le(5R)^d$ because $R$ is an integer. Lemma~\ref{lem:incidence}
with $\rho=5R$, together with $\rho+1\le6R$, therefore gives
\begin{equation}\label{eq:I-upper}
  I_k\le2\abs{X_k}+2\,(6R)^{(d-2)/3}\,(5R)^{2d/3}\,\abs{Y_k}
  \le2\abs{X_k}+2\cdot6^{d}\,R^{d-2/3}\,\abs{Y_k}.
\end{equation}
We now choose $L=4\cdot6^d$. Then~\eqref{eq:I-lower} gives
$2\cdot6^dR^{d-2/3}\abs{Y_k}\le\tfrac12I_k$, and~\eqref{eq:I-upper}
becomes $I_k\le2\abs{X_k}+\tfrac12I_k$. Since $I_k$ is finite, we conclude
that $I_k\le4\abs{X_k}$, and by~\eqref{eq:mass-vs-incidences},
\begin{equation}\label{eq:mass-one-cube}
  \sum_{y\in Y_k}K(y)\le4\,R^{2-d}\,\abs{X\cap Q_k^*} .
\end{equation}

The sets $Y_k$, $k\in\Z^d$, form a partition of
$\{y\in\Z^d:K(y)>LR^{4/3}\}$, and every point of $\R^d$ lies in exactly
$5^d$ of the cubes $Q_k^*$. Summing~\eqref{eq:mass-one-cube} over
$k\in\Z^d$ we obtain
\[
  \sum_{\substack{y\in\Z^d\\ K(y)>LR^{4/3}}}K(y)
  \le4\,R^{2-d}\sum_{k\in\Z^d}\abs{X\cap Q_k^*}
  =4\cdot5^d\,R^{2-d}\,\abs{X} ,
\]
which is~\eqref{eq:highmass}.
\end{proof}

\subsection{Summation over the dyadic scales}\label{subsec:telescope}

To sum $J_R^{\mathrm{high}}$ and $J_R^{\mathrm{low}}$ over $R$, we
estimate the increase in the $u$-th power of the partial sum when
we add one dyadic scale.
\begin{lemma}\label{lem:telescope}
Let $1\le u<\infty$. For every $R\in\D$ let $J_R:\Z^d\to[0,\infty)$ be a
bounded function with $\norm{J_R}_1<\infty$, and assume that $J_R=0$ for all
but finitely many $R\in\D$. Then
\begin{equation}\label{eq:telescope}
  \norm[\Big]{\sum_{R\in\D}J_R}_u^u
  \le u\sum_{R\in\D}\norm{J_R}_1
     \Bigl(\sum_{\substack{T\in\D\\ T\le R}}\norm{J_T}_\infty\Bigr)^{u-1}.
\end{equation}
\end{lemma}

\begin{proof}
For $R\in\D$ let $H_R=\sum_{T\in\D,\ T\le R}J_T$, and let $H_{1/2}=0$. Then
$H_R-H_{R/2}=J_R\ge0$ for every $R\in\D$. The mean value theorem gives
$w^u-v^u\le u\,(w-v)\,w^{u-1}$ for all real numbers $0\le v\le w$. Applying
this with $w=H_R(y)$ and $v=H_{R/2}(y)$ we get, for every $y\in\Z^d$ and
$R\in\D$,
\[
  H_R(y)^u-H_{R/2}(y)^u\le u\,J_R(y)\,H_R(y)^{u-1}
  \le u\,J_R(y)\,\norm{H_R}_\infty^{u-1} .
\]
Since $J_R=0$ for all large $R$, summing
$H_R(y)^u-H_{R/2}(y)^u$ over $R\in\D$ gives
$\bigl(\sum_{R\in\D}J_R(y)\bigr)^u$. Hence
\[
  \Bigl(\sum_{R\in\D}J_R(y)\Bigr)^u
  \le u\sum_{R\in\D}J_R(y)\,\norm{H_R}_\infty^{u-1},\qquad y\in\Z^d .
\]
Summing over $y\in\Z^d$ and using
$\norm{H_R}_\infty\le\sum_{T\in\D,\ T\le R}\norm{J_T}_\infty$ we
obtain~\eqref{eq:telescope}.
\end{proof}

\subsection{Proof of the selection estimate}\label{subsec:selection-proof}

We return to $E_R$, $K_R$ and the functions $J_R^{\mathrm{high}}$ and
$J_R^{\mathrm{low}}$ defined in~\eqref{eq:KR} and~\eqref{eq:J-def}.

\begin{proof}[Proof of Proposition~\ref{prop:selection}]
As shown in Section~\ref{subsec:selection-strategy}, it suffices to
prove~\eqref{eq:selection-two}. We apply Lemma~\ref{lem:telescope}
with $u=p'_d$, so that $u-1=(d-2)/2$.

To estimate $\sum_{R\in\D}J_R^{\mathrm{high}}$, we apply
Lemma~\ref{lem:highmass} at each scale $R$ with $X=E_R$, so that
$K=K_R$. By~\eqref{eq:K-sup} and~\eqref{eq:highmass},
\[
  \norm{J_R^{\mathrm{high}}}_\infty\le5^d\,R^2,\qquad
  \norm{J_R^{\mathrm{high}}}_1\le C_d\,R^{2-d}\,\abs{E_R} .
\]
Since $\sum_{T\in\D,\ T\le R}T^2\le\tfrac43R^2$,
Lemma~\ref{lem:telescope} with $u=p'_d$ gives
\begin{align*}
  \norm[\Big]{\sum_{R\in\D}J_R^{\mathrm{high}}}_{p'_d}^{p'_d}
  &\le p'_d\sum_{R\in\D}C_d\,R^{2-d}\,\abs{E_R}
       \Bigl(\tfrac43\cdot5^d\,R^2\Bigr)^{p'_d-1}\\
  &= C_d\sum_{R\in\D}R^{2-d+2(p'_d-1)}\,\abs{E_R}
  = C_d\,\abs{E} ,
\end{align*}
because $2(p'_d-1)=d-2$ and $\sum_{R\in\D}\abs{E_R}=\abs{E}$.

For $\sum_{R\in\D}J_R^{\mathrm{low}}$, we use the restriction
$K_R\le LR^{4/3}$ and the size of each $Y_x$. Since $Y_x\subset\Gamma_x$,
we have
$\sum_{x\in E_R}r_x^{2-d}\ind_{Y_x}\le K_R$, and therefore
$J_R^{\mathrm{low}}\le K_R\,\ind_{\{K_R\le LR^{4/3}\}}\le LR^{4/3}$. Moreover,
by~\eqref{eq:selection-size} and $r_x^{2-d}\le R^{2-d}$ for $x\in E_R$,
\[
  \norm{J_R^{\mathrm{low}}}_1\le\sum_{x\in E_R}r_x^{2-d}\,\abs{Y_x}
  \le2\,R^{2-d}\,R^{(d-2)/3}\,\abs{E_R}=2\,R^{-\alpha}\,\abs{E_R} .
\]
Since $\sum_{T\in\D,\ T\le R}T^{4/3}\le2R^{4/3}$,
Lemma~\ref{lem:telescope} with $u=p'_d$ gives
\[
  \norm[\Big]{\sum_{R\in\D}J_R^{\mathrm{low}}}_{p'_d}^{p'_d}
  \le p'_d\sum_{R\in\D}2\,R^{-\alpha}\,\abs{E_R}\,
       \bigl(2L\,R^{4/3}\bigr)^{p'_d-1}
  = C_d\sum_{R\in\D}R^{-\alpha+\frac43(p'_d-1)}\,\abs{E_R}
  = C_d\,\abs{E} ,
\]
because $\alpha=\tfrac43(p'_d-1)$ by~\eqref{eq:exponent-identities}.

Using~\eqref{eq:selection-split}, the triangle inequality in
$\ell^{p'_d}(\Z^d)$ and~\eqref{eq:selection-two}, we conclude that
\[
  \norm[\Big]{\sum_{x\in E}r_x^{2-d}\,\ind_{Y_x}}_{p'_d}
  \le\norm[\Big]{\sum_{R\in\D}J_R^{\mathrm{high}}}_{p'_d}
     +\norm[\Big]{\sum_{R\in\D}J_R^{\mathrm{low}}}_{p'_d}
  \le C_d\,\abs{E}^{1/p'_d} ,
\]
which is~\eqref{eq:selection}.
\end{proof}

\section{The approximation error in \texorpdfstring{$\ell^2$}{l2}}\label{sec:approx}

In this section we prove that, for every $R\in\D$ and every
$F\in\ell^2(\Z^d)$,
\begin{equation}\label{eq:approx-goal}
  \norm[\Big]{\sup_{r\in\Rad_R}\abs{(B_r-V_r)F}}_{2}
  \le C_d\,R^{-(d-4)/3}\norm{F}_{2}.
\end{equation}
Since $\eta=(d-4)/3$, our goal is precisely~\eqref{eq:approx}.
We recall the approximation $M_r$ of Magyar, Stein and Wainger~\cite{MSW} in
Section~\ref{subsec:approx-msw}. Comparing the multipliers of $M_r$
and $V_r$ in Section~\ref{subsec:approx-decomp}, we decompose $B_r-V_r$
as in~\eqref{eq:error-decomp}. The estimates of~\cite{MSW} apply directly
to $B_r-M_r$ and to the part of $M_r$ with denominators $q>D_R$.
For $q\le D_R$ we must estimate the effect of replacing
$\Psi(q(\xi-\ell/q))$ in~\eqref{eq:msw-piece} by
$\chi(S_{n,R}(\xi-\ell/q))$, where $n=\ord(\ell/q)$.
We do this for each reduced fraction $a/q$ and each divisor $n$ of $q$
in Sections~\ref{subsec:approx-decay}--\ref{subsec:approx-single}.
In Section~\ref{subsec:approx-proof} we sum over $a$, $q$ and $n$ to
complete the proof of Proposition~\ref{prop:approx}.

\subsection{The approximation of Magyar, Stein and Wainger}\label{subsec:approx-msw}

We fix, once and for all, a function $\Psi\in C_c^\infty(\R^d)$ with
\begin{equation}\label{eq:Psi}
  \supp\Psi\subset\bigl[-\tfrac14,\tfrac14\bigr]^d,\qquad
  \Psi(\xi)=1\ \text{ for }\ \xi\in\bigl[-\tfrac18,\tfrac18\bigr]^d .
\end{equation}
For $r\in\Rad$, $q\in\N$ and $a\in\Z$ with $\gcd(a,q)=1$, let $M_r^{a/q}$ be
the operator on $\ell^2(\Z^d)$ with the multiplier
\begin{equation}\label{eq:msw-piece}
  m_r^{a/q}(\xi)=\sum_{\ell\in\Z^d}G(a/q,\ell)\,
     \Psi\bigl(q(\xi-\ell/q)\bigr)\,
     \widehat{\sigma_1}\bigl(r(\xi-\ell/q)\bigr),\qquad\xi\in\R^d .
\end{equation}
The supports of the functions $\xi\mapsto\Psi(q(\xi-\ell/q))$,
$\ell\in\Z^d$, are pairwise disjoint, so for each $\xi$ at most one term
in~\eqref{eq:msw-piece} is nonzero. Since
$\abs{\widehat{\sigma_1}}\le1$, Lemma~\ref{lem:gauss} gives
\begin{equation}\label{eq:msw-piece-bound}
  \norm{m_r^{a/q}}_{L^\infty(\R^d)}
  \le2^{d/2}\norm{\Psi}_{L^\infty}\,q^{-d/2}.
\end{equation}
Because $d\ge5$, the series $\sum_{q\ge1}q\cdot q^{-d/2}$ converges. Hence
the series
\begin{equation}\label{eq:msw}
  M_r=\kappa_d\sum_{q=1}^{\infty}\;\sumstar_{a \bmod q}
      e\Bigl(-\frac{r^2a}{q}\Bigr)\,M_r^{a/q},
  \qquad\kappa_d=\frac{\pi^{d/2}}{\Gamma(d/2)},
\end{equation}
converges absolutely in the operator norm on $\ell^2(\Z^d)$ and defines a
bounded operator $M_r$ on $\ell^2(\Z^d)$.

\begin{theorem}[Magyar--Stein--Wainger~\cite{MSW}]\label{thm:msw}
There is a constant $C_d<\infty$ such that the following two statements
hold.
\begin{enumerate}[label=\textup{(\roman*)},leftmargin=*]
\item For every $q\in\N$, every $a\in\Z$ with $\gcd(a,q)=1$ and every
$F\in\ell^2(\Z^d)$,
\begin{equation}\label{eq:msw-phase}
  \norm[\Big]{\sup_{r\in\Rad}\abs{M_r^{a/q}F}}_{2}
  \le C_d\,q^{-d/2}\norm{F}_2 .
\end{equation}
\item For every $R\in\D$ and every $F\in\ell^2(\Z^d)$,
\begin{equation}\label{eq:msw-error}
  \norm[\Big]{\sup_{r\in\Rad_R}\abs{(B_r-M_r)F}}_{2}
  \le C_d\,R^{2-d/2}\norm{F}_2 .
\end{equation}
\end{enumerate}
\end{theorem}

For~\eqref{eq:msw-phase} we use~\cite[Proposition~3.1(a)]{MSW} at
the exponent $2$, and for~\eqref{eq:msw-error} we use
\cite[Proposition~4.1]{MSW}. Our $B_r$ is the operator $A_\lambda$ of
\cite[(3.1)]{MSW} with $\lambda=r$. We use the definitions of $M_r$
and $M_r^{a/q}$ in~\cite[(3.2)--(3.4)]{MSW} and the same Fourier
transform convention on $\Z^d$ as in~\cite{MSW}.

\subsection{The multiplier of the model and the decomposition of the error}\label{subsec:approx-decomp}

To pass from $M_r$ in~\eqref{eq:msw} to $V_r$, we discard the
denominators $q>D_R$. For $q\le D_R$ we use the order of $\ell/q$
to choose the width of the neighbourhood of $\ell/q$ in the multiplier.

\begin{lemma}\label{lem:V-multiplier}
Let $R\in\D$ and $r\in\Rad_R$. Then, for every $\xi\in\R^d$,
\begin{equation}\label{eq:V-multiplier}
  \widehat{\K_r}(\xi)=\kappa_d\sum_{q=1}^{D_R}\;\sumstar_{a \bmod q}
     e\Bigl(-\frac{r^2a}{q}\Bigr)\sum_{\ell\in\Z^d}G(a/q,\ell)\,
     \chi\bigl(S_{\ord(\ell/q),R}\,(\xi-\ell/q)\bigr)\,
     \widehat{\sigma_1}\bigl(r(\xi-\ell/q)\bigr).
\end{equation}
By~\eqref{eq:order-divides}, the order $\ord(\ell/q)$ divides $q$,
so $\ord(\ell/q)\le q\le D_R$.
\end{lemma}

\begin{proof}
Let $n\in\{1,\dots,D_R\}$ and $\gamma\in\Q^d$. The function
$u\mapsto P_{r,S_{n,R}}(u)\,e(\gamma\cdot u)$ is a Schwartz function on
$\R^d$, and by~\eqref{eq:P-hat} its Fourier transform is
$\zeta\mapsto\chi(S_{n,R}(\zeta-\gamma))\,\widehat{\sigma_1}(r(\zeta-\gamma))$.
The Poisson summation formula~\eqref{eq:poisson} therefore gives, for
$\xi\in\R^d$,
\begin{equation}\label{eq:one-frequency}
  \sum_{z\in\Z^d}P_{r,S_{n,R}}(z)\,e(\gamma\cdot z)\,e(-z\cdot\xi)
  =\sum_{k\in\Z^d}\chi\bigl(S_{n,R}(\xi-\gamma+k)\bigr)\,
     \widehat{\sigma_1}\bigl(r(\xi-\gamma+k)\bigr).
\end{equation}
For each $\xi\in\R^d$ the sum over $k$ in~\eqref{eq:one-frequency}
has at most one nonzero term,
because $\chi$ is supported in $[-\frac1{100},\frac1{100}]^d$ and
$S_{n,R}\ge1$.

To sum over the frequencies, we insert the
definitions~\eqref{eq:model} and~\eqref{eq:W} of $\K_r$ and
$W_{D_R,r^2,n}$ into
$\widehat{\K_r}(\xi)=\sum_{z\in\Z^d}\K_r(z)e(-z\cdot\xi)$ and
apply~\eqref{eq:one-frequency} to a representative $\gamma\in\Q^d$ of each
class $\beta\in\Q^d/\Z^d$. As $\beta$ runs through the classes of order $n$
and $k$ through $\Z^d$, the point $\gamma-k$ runs exactly once through all
$\gamma'\in\Q^d$ with $\ord(\gamma')=n$. Hence
\[
  \widehat{\K_r}(\xi)=\kappa_d\sum_{n=1}^{D_R}\;
     \sum_{\substack{\gamma'\in\Q^d\\ \ord(\gamma')=n}}
     b_{D_R,r^2}(\gamma')\,\chi\bigl(S_{n,R}(\xi-\gamma')\bigr)\,
     \widehat{\sigma_1}\bigl(r(\xi-\gamma')\bigr),
\]
where $b_{D_R,r^2}(\gamma')$ denotes the value of~\eqref{eq:b} at the
class of $\gamma'$. Substituting~\eqref{eq:b}, we may interchange
the sums over $\gamma'$ and $q$ because for fixed $\xi$ only finitely
many terms are nonzero. For fixed $q\le D_R$, the points
$\gamma'\in\Q^d$ with $\ord(\gamma')\mid q$ are, by~\eqref{eq:order-divides},
exactly the points $\gamma'=\ell/q$ with $\ell\in\Z^d$, and then
$q\gamma'=\ell$. This gives~\eqref{eq:V-multiplier}.
\end{proof}

We now compare~\eqref{eq:V-multiplier} with~\eqref{eq:msw}
and~\eqref{eq:msw-piece}. Fix $R\in\D$, a denominator $q\in\N$ with
$q\le D_R$, an integer $a$ coprime to $q$ and a positive divisor $n$ of
$q$. To allow differentiation in the radius, we define the multiplier
$\delta_r^{a/q,n}:\R^d\to\C$ for every real $r\in[R,2R]$ by
\begin{equation}\label{eq:delta-multiplier}
  \delta_r^{a/q,n}(\xi)
  =\sum_{\substack{\ell\in\Z^d\\ \ord(\ell/q)=n}}G(a/q,\ell)\,
     \Bigl[\Psi\bigl(q(\xi-\ell/q)\bigr)
           -\chi\bigl(S_{n,R}(\xi-\ell/q)\bigr)\Bigr]\,
     \widehat{\sigma_1}\bigl(r(\xi-\ell/q)\bigr),
\end{equation}
and denote by $\Delta_r^{a/q,n}$ the operator on $\ell^2(\Z^d)$ with
multiplier $\delta_r^{a/q,n}$. We suppress the dependence of
$\delta_r^{a/q,n}$ and $\Delta_r^{a/q,n}$ on $R$ through $S_{n,R}$.
Distinct frequencies $\ell/q$ of order $n$ are at least $1/n$ apart in
the maximum norm. Since $q\ge n$ and $S_{n,R}\ge n$, both
$\Psi(q\,\cdot\,)$ and $\chi(S_{n,R}\,\cdot\,)$ are supported in
$[-\tfrac1{4n},\tfrac1{4n}]^d$. Thus at most one summand
in~\eqref{eq:delta-multiplier} is nonzero at each $\xi$, and
$\delta_r^{a/q,n}$ is bounded.

Every $\ell\in\Z^d$ satisfies $\ord(\ell/q)=n$ for exactly one divisor
$n$ of $q$. Grouping the frequencies by $n$ in~\eqref{eq:msw},
\eqref{eq:msw-piece} and~\eqref{eq:V-multiplier}, we obtain for every
$R\in\D$ and $r\in\Rad_R$
\begin{equation}\label{eq:error-decomp}
  B_r-V_r=\mathcal E_r^{(1)}+\mathcal E_r^{(2)}+\mathcal E_r^{(3)},
\end{equation}
where
\begin{align}
  \mathcal E_r^{(1)}&=B_r-M_r, \label{eq:E1}\\
  \mathcal E_r^{(2)}&=\kappa_d\sum_{q>D_R}\;\sumstar_{a \bmod q}
     e\Bigl(-\frac{r^2a}{q}\Bigr)\,M_r^{a/q}, \label{eq:E2}\\
  \mathcal E_r^{(3)}&=\kappa_d\sum_{q=1}^{D_R}\;\sumstar_{a \bmod q}
     e\Bigl(-\frac{r^2a}{q}\Bigr)\sum_{n\mid q}\Delta_r^{a/q,n}.
     \label{eq:E3}
\end{align}
By the pointwise triangle inequality followed by the triangle inequality
in $\ell^2(\Z^d)$, it suffices for~\eqref{eq:approx-goal} to prove
\begin{equation}\label{eq:three-errors}
  \norm[\Big]{\sup_{r\in\Rad_R}\abs{\mathcal E_r^{(i)}F}}_{2}
  \le C_d\,R^{-(d-4)/3}\norm{F}_{2},\qquad i=1,2,3,
\end{equation}
for every $R\in\D$ and $F\in\ell^2(\Z^d)$. We use
Theorem~\ref{thm:msw} for $\mathcal E_r^{(1)}$ and $\mathcal E_r^{(2)}$.
For $\mathcal E_r^{(3)}$ we need the following maximal estimate for
fixed $a/q$ and $n$, which we prove in Section~\ref{subsec:approx-single}.

\begin{proposition}\label{prop:single-fraction}
Let $R\in\D$, let $q\in\N$ with $q\le D_R$, let $a\in\Z$ with
$\gcd(a,q)=1$, and let $n\in\N$ be a divisor of $q$. Then, for every
$F\in\ell^2(\Z^d)$,
\begin{equation}\label{eq:single-fraction}
  \norm[\Big]{\sup_{r\in\Rad_R}\abs{\Delta_r^{a/q,n}F}}_{2}
  \le C_d\,q^{-d/2}
     \Bigl(\frac{\max\{q,S_{n,R}\}}{R}\Bigr)^{(d-2)/2}\norm{F}_2 .
\end{equation}
\end{proposition}

The factor $q^{-d/2}$ in~\eqref{eq:single-fraction} comes from the bound
for $\abs{G(a/q,\ell)}$ in Lemma~\ref{lem:gauss}. To see the origin of
the factor $(\max\{q,S_{n,R}\}/R)^{(d-2)/2}$, note that the two
functions in brackets in~\eqref{eq:delta-multiplier} agree near $\ell/q$.
Indeed,
\[
  \Psi\bigl(q(\xi-\ell/q)\bigr)=\chi\bigl(S_{n,R}(\xi-\ell/q)\bigr)=1
  \qquad\text{if}\qquad
  \abs{\xi-\ell/q}_\infty\le\frac{1}{200\max\{q,S_{n,R}\}},
\]
so whenever the two functions differ, we have
$r\abs{\xi-\ell/q}>R/(200\max\{q,S_{n,R}\})$ for $r\in[R,2R]$.
We can then use the decay of $\widehat{\sigma_1}(r(\xi-\ell/q))$
from Lemma~\ref{lem:sigma-decay}.

\subsection{Decay of the Fourier transform of the sphere}\label{subsec:approx-decay}

To take the supremum over $r$ in~\eqref{eq:single-fraction}, we need
decay estimates for both $\widehat{\sigma_1}(r\zeta)$ and its derivative
with respect to $r$.
\begin{lemma}\label{lem:sigma-decay}
For every $\zeta\in\R^d$ and every $r>0$,
\begin{equation}\label{eq:sigma-decay}
  \abs[\big]{\widehat{\sigma_1}(r\zeta)}
  \le C_d\,(1+r\abs{\zeta})^{-(d-1)/2},
  \qquad
  \abs[\Big]{\frac{\partial}{\partial r}\,\widehat{\sigma_1}(r\zeta)}
  \le C_d\,\abs{\zeta}\,(1+r\abs{\zeta})^{-(d-1)/2}.
\end{equation}
\end{lemma}

\begin{proof}
Let $\nu=(d-2)/2$, and for a real number $\mu>-\tfrac12$ let $J_\mu$ be the
Bessel function of the first kind of order $\mu$. We use the formula for
the Fourier transform of spherical measure and the Bessel identities and
bounds in~\cite[Chapter~IV, \S3]{SteinWeiss} and
\cite[Appendix~B]{Grafakos}. For the probability measure $\sigma_1$,
\begin{equation}\label{eq:bessel-sphere}
  \widehat{\sigma_1}(\xi)=\Gamma\bigl(\tfrac d2\bigr)\,2^{\nu}\,j(2\pi\abs{\xi})
  \quad(\xi\in\R^d\setminus\{0\}),
  \qquad\text{where}\quad j(t)=t^{-\nu}J_\nu(t)\quad(t>0).
\end{equation}
The derivative of $j$ is $j'(t)=-t^{-\nu}J_{\nu+1}(t)$ for $t>0$.
For every $\mu>-\tfrac12$ there is a constant $C_\mu<\infty$ such that
\begin{equation}\label{eq:bessel-bound}
  \abs{J_\mu(t)}\le C_\mu\min\{t^{\mu},t^{-1/2}\}\qquad\text{for all } t>0 .
\end{equation}
Applying~\eqref{eq:bessel-bound} with $\mu=\nu$ and with $\mu=\nu+1$ we get
\[
  \abs{j(t)}\le C_d\min\{1,t^{-\nu-1/2}\},\qquad
  \abs{j'(t)}\le C_d\min\{t,t^{-\nu-1/2}\}
  \qquad(t>0).
\]
Since $\nu+\tfrac12=\tfrac{d-1}{2}$, both $\abs{j(t)}$ and $\abs{j'(t)}$ are
at most $C_d(1+t)^{-(d-1)/2}$. For $\zeta\ne0$ we have
$\widehat{\sigma_1}(r\zeta)=\Gamma(\tfrac d2)2^\nu j(2\pi r\abs{\zeta})$ and
$\tfrac{\partial}{\partial r}\widehat{\sigma_1}(r\zeta)
=\Gamma(\tfrac d2)2^\nu\,2\pi\abs{\zeta}\,j'(2\pi r\abs{\zeta})$,
and~\eqref{eq:sigma-decay} follows. For $\zeta=0$ the function
$r\mapsto\widehat{\sigma_1}(r\zeta)$ is identically $1$ and its derivative
is zero, so~\eqref{eq:sigma-decay} also holds at the origin for $C_d\ge1$.
\end{proof}

\subsection{The error for a single fraction}\label{subsec:approx-single}

We apply the decay estimates on dyadic annuli about the frequencies
$\ell/q$ of order $n$.

\begin{proof}[Proof of Proposition~\ref{prop:single-fraction}]
Fix $R\in\D$, $q\in\N$ with $q\le D_R$, $a\in\Z$ coprime to $q$
and a positive divisor $n$ of $q$. Write
\begin{equation}\label{eq:U-omega}
  U=\max\{q,S_{n,R}\},\qquad
  \omega(\zeta)=\Psi(q\zeta)-\chi(S_{n,R}\,\zeta)\quad(\zeta\in\R^d),
\end{equation}
so that the expression in square brackets in~\eqref{eq:delta-multiplier} is
$\omega(\xi-\ell/q)$. Since $q\le D_R\le R$ and $S_{n,R}\le R$
by~\eqref{eq:parameter-ranges}, we have $U\le R$. The goal is the
estimate~\eqref{eq:single-fraction}, in which the right-hand side is
$C_d\,q^{-d/2}(U/R)^{(d-2)/2}\norm{F}_2$. We decompose the multiplier
$\delta_r^{a/q,n}$ according to the size of $R\abs{\xi-\ell/q}$.
Since $\omega$ vanishes near the origin, only scales $2^j$ with
$j\in\Z_{\ge0}$ and $2^j>R/(200U)$ can contribute. Summing the maximal
estimates over these scales will give the factor $(U/R)^{(d-2)/2}$.

To determine which dyadic scales occur in $\delta_r^{a/q,n}$, we
first record the following properties of $\omega$.
\begin{equation}\label{eq:omega-props}
  \norm{\omega}_{L^\infty}\le\norm{\Psi}_{L^\infty}+1,\qquad
  \omega(\zeta)=0\ \text{ if }\ \abs{\zeta}_\infty\le\frac{1}{200\,U},\qquad
  \omega(\zeta)=0\ \text{ if }\ \abs{\zeta}_\infty>\frac{1}{4n} .
\end{equation}
The bound for $\norm{\omega}_{L^\infty}$ follows from $0\le\chi\le1$. If
$\abs{\zeta}_\infty\le(200U)^{-1}$, then
$\abs{q\zeta}_\infty\le\tfrac1{200}$ and
$\abs{S_{n,R}\,\zeta}_\infty\le\tfrac1{200}$, so that
$\Psi(q\zeta)=1=\chi(S_{n,R}\,\zeta)$ by~\eqref{eq:Psi} and~\eqref{eq:chi}.
If $\omega(\zeta)\ne0$, then either $\abs{q\zeta}_\infty\le\tfrac14$ or
$\abs{S_{n,R}\,\zeta}_\infty\le\tfrac1{100}$. Since $q\ge n$ and
$S_{n,R}\ge n$, both cases give $\abs{\zeta}_\infty\le(4n)^{-1}$.

If $\ell,\ell'\in\Z^d$ are distinct and
$\ord(\ell/q)=\ord(\ell'/q)=n$, then $\ell/q-\ell'/q$ is a nonzero element of
$n^{-1}\Z^d$, and so $\abs{\ell/q-\ell'/q}_\infty\ge1/n$. Since
$\omega(\zeta)=0$ for $\abs{\zeta}_\infty>\tfrac1{4n}$
by~\eqref{eq:omega-props}, for every $\xi\in\R^d$ there is
at most one $\ell\in\Z^d$ with $\ord(\ell/q)=n$ and
$\omega(\xi-\ell/q)\ne0$. In particular, the sum
in~\eqref{eq:delta-multiplier} has at most one nonzero term for each $\xi$.

For $t\in[0,\infty)$ let $\rho_0(t)=\ind_{[0,1]}(t)$ and
$\rho_j(t)=\ind_{(2^{j-1},2^j]}(t)$ for $j\in\N$, so that
$\sum_{j\ge0}\rho_j(t)=1$. For $j\ge0$ and $r\in[R,2R]$ we define
\begin{equation}\label{eq:delta-j}
  \delta_{r,j}(\xi)
  =\sum_{\substack{\ell\in\Z^d\\ \ord(\ell/q)=n}}G(a/q,\ell)\,
     \omega(\xi-\ell/q)\,\rho_j\bigl(R\abs{\xi-\ell/q}\bigr)\,
     \widehat{\sigma_1}\bigl(r(\xi-\ell/q)\bigr),\qquad\xi\in\R^d ,
\end{equation}
and we let $H_{r,j}$ be the operator on $\ell^2(\Z^d)$ with the multiplier
$\delta_{r,j}$. Then $\delta_r^{a/q,n}=\sum_{j\ge0}\delta_{r,j}$. If
$\omega(\zeta)\rho_j(R\abs{\zeta})\ne0$, then by~\eqref{eq:omega-props}
\[
  2^j\ge R\abs{\zeta}\ge R\abs{\zeta}_\infty>\frac{R}{200\,U},
  \qquad
  R\abs{\zeta}\le R\sqrt d\,\abs{\zeta}_\infty\le\frac{R\sqrt d}{4n} .
\]
If $j\ge1$ and $\rho_j(R\abs{\zeta})\ne0$, then $R\abs{\zeta}>2^{j-1}$,
so that $2^{j-1}<\tfrac{R\sqrt d}{4n}$ whenever
$\omega(\zeta)\rho_j(R\abs{\zeta})\ne0$. For
$j=0$ the inequality $2^{-1}<\tfrac{R\sqrt d}{4n}$ holds because
$n\le D_R\le R$ and $\sqrt d>2$.
Consequently $\delta_{r,j}=0$ unless $j$ belongs to the finite set
\begin{equation}\label{eq:j-range}
  \mathcal J=\Bigl\{j\in\Z:\ j\ge0,\ 2^j>\frac{R}{200\,U},\
     2^{j-1}<\frac{R\sqrt d}{4n}\Bigr\},
\end{equation}
and, for every $r\in\Rad_R$,
\begin{equation}\label{eq:Delta-sum}
  \Delta_r^{a/q,n}=\sum_{j\in\mathcal J}H_{r,j}.
\end{equation}

We next estimate the supremum over $r\in\Rad_R$ for each summand
$H_{r,j}$ in~\eqref{eq:Delta-sum}. We claim that for every
$j\in\mathcal J$ and every $F\in\ell^2(\Z^d)$,
\begin{equation}\label{eq:piece-max}
  \norm[\Big]{\sup_{r\in\Rad_R}\abs{H_{r,j}F}}_{2}
  \le C_d\,q^{-d/2}\,2^{-j(d-2)/2}\norm{F}_2 .
\end{equation}
We first estimate the multiplier $\delta_{r,j}$ in~\eqref{eq:delta-j}
and its derivative with respect to $r$. Fix
$\xi\in\R^d$. At most one $\ell\in\Z^d$ with $\ord(\ell/q)=n$
satisfies $\omega(\xi-\ell/q)\rho_j(R\abs{\xi-\ell/q})\ne0$.
If there is no such $\ell$, then $\delta_{r,j}(\xi)=0$ and
$\partial_r\delta_{r,j}(\xi)=0$ for every $r\in[R,2R]$.
Otherwise set
$\zeta=\xi-\ell/q$. We have $\abs{\zeta}\le2^j/R$ and, for $j\ge1$,
$r\abs{\zeta}\ge R\abs{\zeta}>2^{j-1}$. Hence
$(1+r\abs{\zeta})^{-(d-1)/2}\le2^{(d-1)/2}\,2^{-j(d-1)/2}$ for all $j\ge0$.
Lemma~\ref{lem:gauss}, the bound
$\norm{\omega}_{L^\infty}\le\norm{\Psi}_{L^\infty}+1$
from~\eqref{eq:omega-props} and
Lemma~\ref{lem:sigma-decay} therefore give, for all $r\in[R,2R]$ and
$\xi\in\R^d$,
\begin{equation}\label{eq:piece-symbol}
  \abs{\delta_{r,j}(\xi)}\le C_d\,q^{-d/2}\,2^{-j(d-1)/2},
  \qquad
  \abs[\Big]{\frac{\partial}{\partial r}\delta_{r,j}(\xi)}
  \le C_d\,q^{-d/2}\,\frac{2^j}{R}\,2^{-j(d-1)/2} .
\end{equation}
In particular $\delta_{r,j}$ and
$\tfrac{\partial}{\partial r}\delta_{r,j}$ are bounded, and for
$r\in[R,2R]$ we let $\dot H_{r,j}$ be the operator on $\ell^2(\Z^d)$ with the
multiplier $\tfrac{\partial}{\partial r}\delta_{r,j}$. By Plancherel's
theorem and~\eqref{eq:piece-symbol}, for every $F\in\ell^2(\Z^d)$ and
$r\in[R,2R]$,
\begin{equation}\label{eq:piece-L2}
  \norm{H_{r,j}F}_2\le C_d\,q^{-d/2}\,2^{-j(d-1)/2}\norm{F}_2,
  \qquad
  \norm{\dot H_{r,j}F}_2\le C_d\,q^{-d/2}\,\frac{2^j}{R}\,
     2^{-j(d-1)/2}\norm{F}_2 .
\end{equation}

Now let $F:\Z^d\to\C$ be finitely supported and let $x\in\Z^d$. By Fourier
inversion,
\[
  H_{r,j}F(x)=\int_{[0,1)^d}\delta_{r,j}(\xi)\,\widehat F(\xi)\,
     e(x\cdot\xi)\,\dd\xi,\qquad r\in[R,2R].
\]
For each $\xi$, the function $r\mapsto\delta_{r,j}(\xi)$ is continuously
differentiable on $[R,2R]$. By~\eqref{eq:piece-symbol} the derivative
is bounded uniformly in $\xi$ and $r$. Since $\widehat F$ is bounded,
we may differentiate under the integral to obtain
$\frac{\partial}{\partial r}H_{r,j}F(x)=\dot H_{r,j}F(x)$.
Integrating the derivative of $\abs{H_{r,j}F(x)}^2$ from $R$ to
$r\in[R,2R]$, we get
\begin{align*}
  \abs{H_{r,j}F(x)}^2
  &=\abs{H_{R,j}F(x)}^2+\int_R^{r}2\,\mathrm{Re}\Bigl(
     \overline{H_{s,j}F(x)}\,\dot H_{s,j}F(x)\Bigr)\,\dd s\\
  &\le\abs{H_{R,j}F(x)}^2
     +2\int_R^{2R}\abs{H_{s,j}F(x)}\,\abs{\dot H_{s,j}F(x)}\,\dd s .
\end{align*}
The right-hand side does not depend on $r$. Taking the supremum over
$r\in\Rad_R\subset[R,2R]$, summing over $x\in\Z^d$, and applying the
Cauchy--Schwarz inequality in $x$ and then~\eqref{eq:piece-L2}, we obtain
\begin{align*}
  \norm[\Big]{\sup_{r\in\Rad_R}\abs{H_{r,j}F}}_{2}^2
  &\le\norm{H_{R,j}F}_2^2
     +2\int_R^{2R}\norm{H_{s,j}F}_2\,\norm{\dot H_{s,j}F}_2\,\dd s\\
  &\le C_d\,q^{-d}\Bigl(2^{-j(d-1)}
       +2R\cdot\frac{2^j}{R}\,2^{-j(d-1)}\Bigr)\norm{F}_2^2
   \le C_d\,q^{-d}\,2^{-j(d-2)}\norm{F}_2^2 .
\end{align*}
This proves~\eqref{eq:piece-max} for finitely supported $F$. Since
$\Rad_R$ is a finite set and each $H_{r,j}$ is bounded on $\ell^2(\Z^d)$,
both sides of~\eqref{eq:piece-max} depend continuously on $F\in\ell^2(\Z^d)$,
and~\eqref{eq:piece-max} extends to all $F\in\ell^2(\Z^d)$ by density.

We now sum~\eqref{eq:piece-max} over $j\in\mathcal J$. Applying the
triangle inequality in $\ell^2(\Z^d)$ to~\eqref{eq:Delta-sum} and using
the lower bound on $2^j$ in~\eqref{eq:j-range}, we obtain for every
$F\in\ell^2(\Z^d)$
\[
  \norm[\Big]{\sup_{r\in\Rad_R}\abs{\Delta_r^{a/q,n}F}}_{2}
  \le\sum_{j\in\mathcal J}
     \norm[\Big]{\sup_{r\in\Rad_R}\abs{H_{r,j}F}}_{2}
  \le C_d\,q^{-d/2}\sum_{\substack{j\ge0\\ 2^j>R/(200U)}}
     2^{-j(d-2)/2}\,\norm{F}_2 .
\]
Let $j_0$ be the smallest integer $j\ge0$ with $2^j>R/(200U)$. Then
\begin{align*}
  \sum_{\substack{j\ge0\\ 2^j>R/(200U)}}2^{-j(d-2)/2}
  &=\sum_{i=0}^{\infty}2^{-(j_0+i)(d-2)/2}\\
  &\le\Bigl(\frac{R}{200\,U}\Bigr)^{-(d-2)/2}\sum_{i=0}^{\infty}2^{-i(d-2)/2}
  \le C_d\,\Bigl(\frac{U}{R}\Bigr)^{(d-2)/2}.
\end{align*}
Substituting the bound $C_d(U/R)^{(d-2)/2}$ for the sum over $j$
and recalling that $U=\max\{q,S_{n,R}\}$ proves~\eqref{eq:single-fraction}.
\end{proof}

\subsection{Proof of Proposition~\ref{prop:approx}}\label{subsec:approx-proof}

We now sum the estimates for $\Delta_r^{a/q,n}$ and combine them with
the maximal estimates for $M_r^{a/q}$ and $B_r-M_r$.

\begin{proof}[Proof of Proposition~\ref{prop:approx}]
Let $R\in\D$ and $F\in\ell^2(\Z^d)$. By the reduction in
Section~\ref{subsec:approx-decomp}, it suffices to prove~\eqref{eq:three-errors}
for $i=1,2,3$. Recall from~\eqref{eq:parameter-ranges} that
$\tfrac12R^{2/3}\le D_R\le R^{2/3}$.

For $\mathcal E_r^{(1)}=B_r-M_r$ we use~\eqref{eq:msw-error}.
Since $R\ge1$ and $\tfrac d2-2=\tfrac{d-4}{2}\ge\tfrac{d-4}{3}$, we have
\[
  \norm[\Big]{\sup_{r\in\Rad_R}\abs{\mathcal E_r^{(1)}F}}_2
  \le C_d\,R^{2-d/2}\norm{F}_2\le C_d\,R^{-(d-4)/3}\norm{F}_2 .
\]

For $\mathcal E_r^{(2)}$ we sum over the denominators $q>D_R$.
Since the factors $e(-r^2a/q)$ in~\eqref{eq:E2} have modulus one, we have
pointwise on $\Z^d$
\[
  \sup_{r\in\Rad_R}\abs{\mathcal E_r^{(2)}F}
  \le\kappa_d\sum_{q>D_R}\;\sumstar_{a \bmod q}\;
     \sup_{r\in\Rad}\abs{M_r^{a/q}F} .
\]
By the triangle inequality in $\ell^2(\Z^d)$ and~\eqref{eq:msw-phase}, and
since the sum over $a$ has at most $q$ terms,
\[
  \norm[\Big]{\sup_{r\in\Rad_R}\abs{\mathcal E_r^{(2)}F}}_2
  \le C_d\sum_{q>D_R}q\cdot q^{-d/2}\norm{F}_2
  \le C_d\,D_R^{\,2-d/2}\norm{F}_2
  \le C_d\,R^{-(d-4)/3}\norm{F}_2 .
\]
Here we used $\sum_{q>D}q^{1-d/2}\le\int_D^\infty t^{1-d/2}\,\dd t
=\tfrac{2}{d-4}D^{2-d/2}$ for $D\ge1$, and
$D_R^{\,2-d/2}\le(\tfrac12R^{2/3})^{-(d-4)/2}=2^{(d-4)/2}R^{-(d-4)/3}$.

It remains to estimate $\mathcal E_r^{(3)}$. For each
$q\in\{1,\ldots,D_R\}$ and each divisor $n$ of $q$, we apply
Proposition~\ref{prop:single-fraction} to the operators
$\Delta_r^{a/q,n}$ in~\eqref{eq:E3}. Since there are at most $q$ choices
of $a$ for each $q$, the triangle inequality in $\ell^2(\Z^d)$ gives
\begin{equation}\label{eq:E3-sum}
  \norm[\Big]{\sup_{r\in\Rad_R}\abs{\mathcal E_r^{(3)}F}}_2
  \le C_d\sum_{q=1}^{D_R}\sum_{n\mid q}q^{1-d/2}
     \Bigl(\frac{\max\{q,S_{n,R}\}}{R}\Bigr)^{(d-2)/2}\norm{F}_2 .
\end{equation}
We use
$\max\{q,S_{n,R}\}^{(d-2)/2}\le q^{(d-2)/2}+S_{n,R}^{(d-2)/2}$, and we
estimate separately the double sum with the factor $(q/R)^{(d-2)/2}$ and
the double sum with the factor $(S_{n,R}/R)^{(d-2)/2}$.

In the double sum with the factor $(q/R)^{(d-2)/2}$ we have
$q^{1-d/2}\,q^{(d-2)/2}=1$, and the number of pairs
$(q,n)$ with $q\le D_R$ and $n\mid q$ is
$\sum_{n=1}^{D_R}\lfloor D_R/n\rfloor\le D_R(1+\log D_R)$. Hence
\begin{align*}
  \sum_{q=1}^{D_R}\sum_{n\mid q}q^{1-d/2}\Bigl(\frac{q}{R}\Bigr)^{(d-2)/2}
  &\le R^{-(d-2)/2}\,D_R\,(1+\log D_R)\\
  &\le R^{-\frac{d-2}{2}+\frac23}\,(1+\log R)
  = R^{-\frac{d-4}{3}}\cdot R^{-\frac{d-2}{6}}(1+\log R),
\end{align*}
and $R^{-(d-2)/6}(1+\log R)\le R^{-1/2}(1+\log R)\le2$ for $R\ge1$.

In the double sum with the factor $(S_{n,R}/R)^{(d-2)/2}$ we write $q=nk$
with $k\in\N$ and recall that $S_{n,R}=nR^{1/3}$. Since
$\tfrac d2-1\ge\tfrac32$, the series $\sum_{k\ge1}k^{1-d/2}$ converges, and
\begin{align*}
  \sum_{q=1}^{D_R}\sum_{n\mid q}q^{1-d/2}
     \Bigl(\frac{S_{n,R}}{R}\Bigr)^{(d-2)/2}
  &\le\sum_{n=1}^{D_R}\bigl(nR^{-2/3}\bigr)^{(d-2)/2}
     \sum_{k=1}^{\infty}(nk)^{1-d/2}\\
  &= R^{-\frac{d-2}{3}}\sum_{n=1}^{D_R}\sum_{k=1}^{\infty}k^{1-d/2}\\
  &\le C_d\,R^{-\frac{d-2}{3}}\,D_R
  \le C_d\,R^{-\frac{d-4}{3}} .
\end{align*}
Substituting the bounds for the contributions of $q^{(d-2)/2}$ and
$S_{n,R}^{(d-2)/2}$ into~\eqref{eq:E3-sum} gives~\eqref{eq:three-errors}
for $i=3$.

By~\eqref{eq:error-decomp}, the triangle inequality,
and~\eqref{eq:three-errors} for $i=1,2,3$, we obtain~\eqref{eq:approx-goal}.
\end{proof}

\section{Arithmetic factors and column sums of the model kernels}\label{sec:arithmetic}

To prove Proposition~\ref{prop:column}, we estimate the contribution
of each order $n$ to the column sum in~\eqref{eq:column}.
In the kernel~\eqref{eq:model} the factor $W_{D_R,r^2,n}$ is
$n\Z^d$-periodic. In Section~\ref{subsec:finite} we prove a maximal
inequality for convolution with $W_{D,m,n}$ on $(\Z/n\Z)^d$
(Lemma~\ref{lem:finite}). Here we use it to bound the average of
$\sup_{m\in\Z}\abs{W_{D,m,n}}$ over one period.
In Section~\ref{sec:adjoint} we use the full maximal inequality
to prove Proposition~\ref{prop:adjoint}. In Section~\ref{subsec:cap}
we estimate the smoothed spherical measure $P_{r,S}$ pointwise
(Lemma~\ref{lem:cap}). We combine the periodic average and the
pointwise bound in Section~\ref{subsec:column-proof}.

\subsection{A maximal inequality on the finite group
\texorpdfstring{$(\Z/n\Z)^d$}{(Z/nZ)\textasciicircum d}}\label{subsec:finite}

Let $n\in\N$ and $\G_n=(\Z/n\Z)^d$. We identify functions on $\G_n$ with
$n\Z^d$-periodic functions on $\Z^d$. We equip $\G_n$ with the normalised
counting measure, so that for $F,H:\G_n\to\C$ and $1\le v<\infty$,
\begin{align*}
  \norm{F}_{L^v(\G_n)}&=\Bigl(n^{-d}\sum_{z\in\G_n}\abs{F(z)}^v\Bigr)^{1/v},\\
  (H*F)(z)&=n^{-d}\sum_{w\in\G_n}H(z-w)\,F(w)\quad(z\in\G_n).
\end{align*}
The characters of $\G_n$ are the functions $z\mapsto e(\beta\cdot z)$ with
$\beta\in n^{-1}\Z^d/\Z^d$, that is, with $\beta\in\Q^d/\Z^d$ and
$\ord(\beta)\mid n$. For $F:\G_n\to\C$ and $\beta\in n^{-1}\Z^d/\Z^d$ let
\[
  \widehat F(\beta)=n^{-d}\sum_{z\in\G_n}F(z)\,e(-\beta\cdot z).
\]
Then, for all $F,H:\G_n\to\C$,
\begin{equation}\label{eq:finite-fourier}
\begin{gathered}
  F(z)=\sum_{\beta\in n^{-1}\Z^d/\Z^d}\widehat F(\beta)\,e(\beta\cdot z),
  \qquad
  \norm{F}_{L^2(\G_n)}^2=\sum_{\beta\in n^{-1}\Z^d/\Z^d}\abs{\widehat F(\beta)}^2,
  \\
  \widehat{H*F}(\beta)=\widehat H(\beta)\,\widehat F(\beta).
\end{gathered}
\end{equation}
By its definition~\eqref{eq:W}, the function $W_{D,m,n}$, regarded as a
function on $\G_n$, has the Fourier coefficients
\begin{equation}\label{eq:W-coefficients}
  \widehat{W_{D,m,n}}(\beta)=
  \begin{cases}
    b_{D,m}(\beta) & \text{if } \ord(\beta)=n,\\
    0 & \text{if } \ord(\beta)\ne n,
  \end{cases}
  \qquad\beta\in n^{-1}\Z^d/\Z^d .
\end{equation}
For $F:\G_n\to\C$ we define the maximal function $\A_nF:\G_n\to[0,\infty)$ by
\begin{equation}\label{eq:An}
  \A_nF(z)=\sup_{D\in\N}\,\sup_{m\in\Z}\,\abs{(W_{D,m,n}*F)(z)},
  \qquad z\in\G_n .
\end{equation}
At a centre $h$ with radius $r_h\in\Rad_{R_h}$ we will use
$m=r_h^2$ and $D=D_{R_h}$. Taking the supremum over both parameters
allows the radius and the upper limit on the denominators to vary
with $h$.

\begin{lemma}\label{lem:finite}
For every $n\in\N$, every $v\in[1,2]$ and every $F:\G_n\to\C$,
\begin{equation}\label{eq:finite}
  \norm{\A_nF}_{L^v(\G_n)}\le C_d\,n^{1-d+d/v}\,\norm{F}_{L^v(\G_n)} .
\end{equation}
\end{lemma}

\begin{proof}
We first prove~\eqref{eq:finite} for $v=2$ by decomposing $W_{D,m,n}$
according to the denominator $q$. The case $1\le v<2$ will follow by
comparing the $L^v$ and $L^2$ norms on $\G_n$.

Fix $n\in\N$ and let $q\in\N$ be a multiple of $n$. In the sum
over $a$ in~\eqref{eq:b}, the dependence on $m\in\Z$ is through
its residue class modulo $q$. For $j\in\Z/q\Z$ and
$\beta\in\Q^d/\Z^d$ with $\ord(\beta)=n$ we put
\[
  t_{q,j}(\beta)=\sumstar_{a \bmod q}e\Bigl(-\frac{ja}{q}\Bigr)\,G(a/q,q\beta),
\]
and for $F:\G_n\to\C$ we define $T_{q,j}F:\G_n\to\C$ by
\[
  T_{q,j}F(z)=\sum_{\substack{\beta\in n^{-1}\Z^d/\Z^d\\ \ord(\beta)=n}}
     t_{q,j}(\beta)\,\widehat F(\beta)\,e(\beta\cdot z).
\]
Let $D\in\N$ and $m\in\Z$. By the definition~\eqref{eq:b},
$b_{D,m}(\beta)=\sum_{q\le D,\ n\mid q}t_{q,\,m \bmod q}(\beta)$ for every
$\beta$ of order $n$. By~\eqref{eq:W-coefficients}
and~\eqref{eq:finite-fourier},
\[
  W_{D,m,n}*F=\sum_{\substack{1\le q\le D\\ n\mid q}}T_{q,\,m \bmod q}F .
\]
Taking absolute values and then the supremum over $D$ and $m$ we obtain the
pointwise bound
\begin{equation}\label{eq:An-pointwise}
  \A_nF(z)\le\sum_{k=1}^{\infty}\,\max_{j\in\Z/nk\Z}\abs{T_{nk,j}F(z)},
  \qquad z\in\G_n .
\end{equation}

For each multiple $q\in\N$ of $n$, we estimate the maximum over
the residue classes $j\in\Z/q\Z$ in~\eqref{eq:An-pointwise}. We claim that
\begin{equation}\label{eq:fixed-q}
  \norm[\Big]{\max_{j\in\Z/q\Z}\abs{T_{q,j}F}}_{L^2(\G_n)}
  \le2^{d/2}\,q^{1-d/2}\,\norm{F}_{L^2(\G_n)} .
\end{equation}
Fix $\beta\in\Q^d/\Z^d$ with $\ord(\beta)=n$. The function $j\mapsto t_{q,j}(\beta)$ on
$\Z/q\Z$ is a linear combination of the characters $j\mapsto e(-ja/q)$,
$a\in\{1,\dots,q\}$, $\gcd(a,q)=1$, with the coefficients $G(a/q,q\beta)$.
These characters are pairwise orthogonal on $\Z/q\Z$, and each has squared
norm $q$ with respect to counting measure. By Lemma~\ref{lem:gauss},
\begin{equation}\label{eq:t-square}
  \sum_{j\in\Z/q\Z}\abs{t_{q,j}(\beta)}^2
  =q\sumstar_{a \bmod q}\abs{G(a/q,q\beta)}^2
  \le q\cdot q\cdot2^d\,q^{-d}=2^d\,q^{2-d}.
\end{equation}
For each $z\in\G_n$ we bound $\max_j\abs{T_{q,j}F(z)}^2$ by
$\sum_j\abs{T_{q,j}F(z)}^2$. Applying Plancherel's identity
in~\eqref{eq:finite-fourier} to each $T_{q,j}F$, we obtain
\begin{align*}
  \norm[\Big]{\max_{j\in\Z/q\Z}\abs{T_{q,j}F}}_{L^2(\G_n)}^2
  \le\sum_{j\in\Z/q\Z}\norm{T_{q,j}F}_{L^2(\G_n)}^2
  &=\sum_{\substack{\beta\in n^{-1}\Z^d/\Z^d\\ \ord(\beta)=n}}
     \abs{\widehat F(\beta)}^2\sum_{j\in\Z/q\Z}\abs{t_{q,j}(\beta)}^2\\
  &\le2^d\,q^{2-d}\,\norm{F}_{L^2(\G_n)}^2 ,
\end{align*}
where we used~\eqref{eq:t-square} to sum over $j$ and
\eqref{eq:finite-fourier} to bound the sum of $\abs{\widehat F(\beta)}^2$
over $\ord(\beta)=n$ by $\norm{F}_{L^2(\G_n)}^2$.
Taking square roots proves~\eqref{eq:fixed-q}.

Taking the $L^2(\G_n)$ norm in~\eqref{eq:An-pointwise} and applying
the triangle inequality and~\eqref{eq:fixed-q} with $q=nk$, we obtain
\[
  \norm{\A_nF}_{L^2(\G_n)}
  \le\sum_{k=1}^{\infty}2^{d/2}\,(nk)^{1-d/2}\,\norm{F}_{L^2(\G_n)}
  =2^{d/2}\Bigl(\sum_{k=1}^{\infty}k^{1-d/2}\Bigr)\,n^{1-d/2}\,
     \norm{F}_{L^2(\G_n)} .
\]
Since $\tfrac d2-1\ge\tfrac32$, the series
$\sum_{k=1}^{\infty}k^{1-d/2}$ converges. This proves~\eqref{eq:finite}
for $v=2$, since $1-d+\tfrac d2=1-\tfrac d2$.

Now let $1\le v<2$. Since $\G_n$ carries a probability measure,
$\norm{\A_nF}_{L^v(\G_n)}\le\norm{\A_nF}_{L^2(\G_n)}$. On the other hand,
$\bigl(\sum_{z}\abs{F(z)}^2\bigr)^{1/2}\le\bigl(\sum_{z}\abs{F(z)}^v\bigr)^{1/v}$
for $v\le2$, and therefore
\[
  \norm{F}_{L^2(\G_n)}=n^{-d/2}\Bigl(\sum_{z\in\G_n}\abs{F(z)}^2\Bigr)^{1/2}
  \le n^{-d/2}\Bigl(\sum_{z\in\G_n}\abs{F(z)}^v\Bigr)^{1/v}
  =n^{-d/2+d/v}\,\norm{F}_{L^v(\G_n)} .
\]
We now use~\eqref{eq:finite} at $v=2$ to bound
$\norm{\A_nF}_{L^2(\G_n)}$ and then estimate $\norm{F}_{L^2(\G_n)}$
in terms of $\norm{F}_{L^v(\G_n)}$. Thus
\begin{align*}
  \norm{\A_nF}_{L^v(\G_n)}\le C_d\,n^{1-d/2}\,\norm{F}_{L^2(\G_n)}
  &\le C_d\,n^{1-d/2}\cdot n^{-d/2+d/v}\,\norm{F}_{L^v(\G_n)}\\
  &=C_d\,n^{1-d+d/v}\,\norm{F}_{L^v(\G_n)} . \qedhere
\end{align*}
\end{proof}

The case $v=1$ of Lemma~\ref{lem:finite} gives a bound for the average of
$\sup_{m}\abs{W_{D,m,n}}$ over a period.

\begin{corollary}\label{cor:W-average}
For every $n\in\N$ and every $D\in\N$,
\begin{equation}\label{eq:W-average}
  \sum_{z\in\G_n}\,\sup_{m\in\Z}\abs{W_{D,m,n}(z)}\le C_d\,n^{d+1}.
\end{equation}
\end{corollary}

\begin{proof}
Let $F=n^d\,\ind_{\{0\}}$ on $\G_n$. Then $\norm{F}_{L^1(\G_n)}=1$, and
$W_{D,m,n}*F=W_{D,m,n}$ for all $D\in\N$ and $m\in\Z$. Hence
$\sup_{m\in\Z}\abs{W_{D,m,n}(z)}\le\A_nF(z)$ for every $z\in\G_n$, and
Lemma~\ref{lem:finite} with $v=1$ gives
\[
  n^{-d}\sum_{z\in\G_n}\,\sup_{m\in\Z}\abs{W_{D,m,n}(z)}
  \le\norm{\A_nF}_{L^1(\G_n)}\le C_d\,n\,\norm{F}_{L^1(\G_n)}=C_d\,n .
  \qedhere
\]
\end{proof}

\subsection{A pointwise bound for the smoothed spheres}\label{subsec:cap}

For the column sum we need a bound for $P_{r,S}(z)$ that is uniform
in $r\in[R,2R]$ and summable in $z\in\Z^d$.
\begin{lemma}\label{lem:cap}
Let $R>0$, $r\in[R,2R]$ and $S\in(0,R]$. Then, for every $z\in\R^d$,
\begin{equation}\label{eq:cap}
  \abs{P_{r,S}(z)}\le C_d\,R^{1-d}\,S^{-1}\,
     \Bigl(1+\frac{\abs{z}}{R}\Bigr)^{-d-2}.
\end{equation}
\end{lemma}

The factor $R^{1-d}S^{-1}$ in~\eqref{eq:cap} is comparable to the
reciprocal of the volume of the annulus
$\{z\in\R^d:\abs{\abs{z}-r}\le S\}$. In the proof it comes from the
factor $S^{-d}$ in $\phi_S$ and a bound of order $(S/R)^{d-1}$ for
the $\sigma_r$-measure of a cap of radius $S$.

\begin{proof}
To estimate the integral in~\eqref{eq:P}, we first show that for
every $z\in\R^d$ and every $w>0$,
\begin{equation}\label{eq:cap-measure}
  \sigma_r\bigl(\{\theta\in\R^d:\abs{\theta-z}\le w\}\bigr)
  \le C_d\Bigl(\frac{w}{r}\Bigr)^{d-1}.
\end{equation}
If $2w>r$, then~\eqref{eq:cap-measure} holds with $C_d=2^{d-1}$
because $\sigma_r$ is a probability measure. Suppose $2w\le r$.
If the ball $\{\theta:\abs{\theta-z}\le w\}$ misses the sphere of
radius $r$, its $\sigma_r$-measure is zero. Otherwise choose a point
$\theta_0$ in the ball with $\abs{\theta_0}=r$. The ball is contained
in $\{\theta:\abs{\theta-\theta_0}\le2w\}$. By rotation invariance
and scaling, with $e_1=(1,0,\dots,0)$,
\[
  \sigma_r\bigl(\{\theta:\abs{\theta-\theta_0}\le2w\}\bigr)
  =\sigma_1\bigl(\{\theta:\abs{\theta-e_1}\le\tau\}\bigr),
  \qquad\tau=\frac{2w}{r}\le1 .
\]
A point $\theta=(\theta_1,\theta')$ of the unit sphere with
$\abs{\theta-e_1}\le\tau\le1$ satisfies $\theta_1\ge\tfrac12$ and
$\abs{\theta'}\le\tau$. On the hemisphere $\{\theta_1>0\}$, which is the
graph of $\theta'\mapsto(1-\abs{\theta'}^2)^{1/2}$, the measure $\sigma_1$
has the density $c_d\,\theta_1^{-1}$ with respect to the Lebesgue measure
$\dd\theta'$ on $\R^{d-1}$, where $c_d$ is the reciprocal of the surface
area of the unit sphere. Hence
\[
  \sigma_1\bigl(\{\theta:\abs{\theta-e_1}\le\tau\}\bigr)
  \le2c_d\int_{\abs{\theta'}\le\tau}\dd\theta'=C_d\,\tau^{d-1},
\]
which proves~\eqref{eq:cap-measure}.

Fix $z\in\R^d$. Before applying~\eqref{eq:cap-measure} to the integral
of $\phi_S(z-\theta)$ against $\sigma_r$, we extract the factor
$(1+\abs{z}/R)^{-d-2}$ in~\eqref{eq:cap}.
Since $\phi$ is a Schwartz function,
$\abs{\phi(u)}\le C_d(1+\abs{u})^{-2d-3}$ for all $u\in\R^d$. If
$\abs{\theta}=r\le2R$, then, because $S\le R$,
\[
  1+\frac{\abs{z}}{R}\le1+\frac{\abs{z-\theta}}{R}+\frac{\abs{\theta}}{R}
  \le3\Bigl(1+\frac{\abs{z-\theta}}{S}\Bigr).
\]
Therefore, for every $\theta$ with $\abs{\theta}=r$,
\[
  \abs{\phi_S(z-\theta)}
  \le C_d\,S^{-d}\Bigl(1+\frac{\abs{z-\theta}}{S}\Bigr)^{-2d-3}
  \le C_d\,3^{d+2}\,S^{-d}\Bigl(1+\frac{\abs{z}}{R}\Bigr)^{-d-2}
       \Bigl(1+\frac{\abs{z-\theta}}{S}\Bigr)^{-d-1}.
\]
Integrating with respect to $\sigma_r$ we get
\begin{equation}\label{eq:cap-integral}
  \abs{P_{r,S}(z)}\le C_d\,S^{-d}\Bigl(1+\frac{\abs{z}}{R}\Bigr)^{-d-2}
     \int_{\R^d}\Bigl(1+\frac{\abs{z-\theta}}{S}\Bigr)^{-d-1}\dd\sigma_r(\theta).
\end{equation}
We split the domain of integration into the ball $\{\abs{z-\theta}\le S\}$
and the shells $\{2^{i-1}S<\abs{z-\theta}\le2^iS\}$, $i\in\N$. On the $i$-th
shell the integrand is at most $2^{-(i-1)(d+1)}$. By~\eqref{eq:cap-measure}
with $w=2^iS$, and since $r\ge R$,
\begin{align*}
  \int_{\R^d}\Bigl(1+\frac{\abs{z-\theta}}{S}\Bigr)^{-d-1}\dd\sigma_r(\theta)
  &\le\sum_{i=0}^{\infty}2^{-(i-1)(d+1)}\,C_d\Bigl(\frac{2^iS}{R}\Bigr)^{d-1}\\
  &=C_d\,2^{d+1}\Bigl(\frac{S}{R}\Bigr)^{d-1}\sum_{i=0}^{\infty}2^{-2i}
  \le C_d\Bigl(\frac{S}{R}\Bigr)^{d-1}.
\end{align*}
The factor $S^{-d}$ in~\eqref{eq:cap-integral} times $(S/R)^{d-1}$
equals $R^{1-d}S^{-1}$, proving~\eqref{eq:cap}.
\end{proof}

\subsection{Proof of Proposition~\ref{prop:column}}\label{subsec:column-proof}

We use the decay of $P_{r,S}$ to reduce the column sum to averages
of the periodic factor over balls of radius at least $R$.
\begin{proof}[Proof of Proposition~\ref{prop:column}]
Let $R\in\D$, let $E\subset\Z^d$ be finite, let $r_h\in\Rad_R$ for $h\in E$,
and let $y\in\Z^d$. By the definition~\eqref{eq:model} of $\K_r$ and the
triangle inequality,
\begin{equation}\label{eq:column-split}
  \sum_{h\in E}\abs{\K_{r_h}(h-y)}\le\kappa_d\sum_{n=1}^{D_R}\Sigma_n,
  \qquad
  \Sigma_n=\sum_{h\in E}\abs{W_{D_R,r_h^2,n}(h-y)}\,
     \abs{P_{r_h,S_{n,R}}(h-y)} .
\end{equation}
We shall prove that
\begin{equation}\label{eq:Sigma-n}
  \Sigma_n\le C_d\,\frac{R\,n}{S_{n,R}}=C_d\,R^{2/3}
  \qquad\text{for every } n\in\{1,\dots,D_R\}.
\end{equation}
Since $D_R\le R^{2/3}$, the bounds~\eqref{eq:column-split}
and~\eqref{eq:Sigma-n} give
$\sum_{h\in E}\abs{\K_{r_h}(h-y)}\le C_dR^{2/3}D_R\le C_dR^{4/3}$, which
is~\eqref{eq:column}.

Fix $n\in\{1,\dots,D_R\}$ and define $H_n:\Z^d\to[0,\infty)$ by
\[
  H_n(z)=\sup_{m\in\Z}\abs{W_{D_R,m,n}(z)},\qquad z\in\Z^d .
\]
The function $H_n$ is $n\Z^d$-periodic. Since $r_h^2\in\Z$ for every
$h\in E$, we have $\abs{W_{D_R,r_h^2,n}(h-y)}\le H_n(h-y)$.
By~\eqref{eq:parameter-ranges} we have $S_{n,R}\le R$, so
Lemma~\ref{lem:cap} applies with $S=S_{n,R}$ and $r=r_h\in[R,2R)$. The points
$h-y$, $h\in E$, are distinct points of $\Z^d$. Hence
\begin{equation}\label{eq:Sigma-n-1}
  \Sigma_n\le C_d\,R^{1-d}\,S_{n,R}^{-1}\sum_{z\in\Z^d}H_n(z)
     \Bigl(1+\frac{\abs{z}}{R}\Bigr)^{-d-2}.
\end{equation}
To estimate the weighted sum of $H_n$ in~\eqref{eq:Sigma-n-1}, fix a real
number $X\ge R$. The ball
$\{z\in\Z^d:\abs{z}\le X\}$ is covered by the sets
$nk+\{0,1,\dots,n-1\}^d$ with $k\in\Z^d$ and
$\abs{k}_\infty\le X/n+1$. There are at most $(2X/n+3)^d\le(5X/n)^d$ such
vectors $k$, because $X\ge R\ge n$, and each set is a complete system of
representatives of $\G_n$. By the periodicity of $H_n$ and
Corollary~\ref{cor:W-average},
\begin{equation}\label{eq:resball}
  \sum_{\substack{z\in\Z^d\\ \abs{z}\le X}}H_n(z)
  \le\Bigl(\frac{5X}{n}\Bigr)^{d}\sum_{w\in\G_n}H_n(w)
  \le C_d\,X^d\,n .
\end{equation}
We split the sum in~\eqref{eq:Sigma-n-1} into the ball $\{\abs{z}\le R\}$
and the shells $\{2^{i-1}R<\abs{z}\le2^iR\}$, $i\in\N$. On the $i$-th shell,
$(1+\abs{z}/R)^{-d-2}\le2^{-(i-1)(d+2)}$. Applying~\eqref{eq:resball} with
$X=2^iR$ we get
\begin{align*}
  \sum_{z\in\Z^d}H_n(z)\Bigl(1+\frac{\abs{z}}{R}\Bigr)^{-d-2}
  &\le\sum_{i=0}^{\infty}2^{-(i-1)(d+2)}\,C_d\,(2^iR)^d\,n\\
  &=C_d\,2^{d+2}\,R^d\,n\sum_{i=0}^{\infty}2^{-2i}
  \le C_d\,R^d\,n .
\end{align*}
Using the bound $C_dR^dn$ for the weighted sum of $H_n$
in~\eqref{eq:Sigma-n-1}, we obtain
$\Sigma_n\le C_dR^{1-d}S_{n,R}^{-1}R^dn=C_dRn/S_{n,R}$.
Since $S_{n,R}=nR^{1/3}$, this proves~\eqref{eq:Sigma-n} and hence
\eqref{eq:column}.
\end{proof}

\section{The adjoint estimate for the model kernels}\label{sec:adjoint}

We prove Proposition~\ref{prop:adjoint}. Fix a finite set
$E\subset\Z^d$ and, for each $h\in E$, a radius $r_h\in\Rad$ and a
coefficient $\varepsilon_h\in\C$ with $\abs{\varepsilon_h}\le1$.
Let $R_h\in\D$ be the unique scale with $r_h\in\Rad_{R_h}$.
We must prove~\eqref{eq:adjoint-model} with a constant independent of
$E$, the radii $(r_h)_{h\in E}$ and the coefficients
$(\varepsilon_h)_{h\in E}$. In norm notation our goal is
\begin{equation}\label{eq:adjoint-goal}
  \norm[\Big]{\sum_{h\in E}\varepsilon_h\,\K_{r_h}(h-\,\cdot\,)}_{p'_d}
  \le C_d\,\abs{E}^{1/p'_d},\qquad p'_d=\frac d2 ,
\end{equation}
where $\sum_{h\in E}\varepsilon_h\K_{r_h}(h-\,\cdot\,)$ denotes the function
$y\mapsto\sum_{h\in E}\varepsilon_h\K_{r_h}(h-y)$ on $\Z^d$.
We may assume $E\ne\varnothing$, since the sum is zero for $E=\varnothing$.

\subsection{Decomposition by the order of the frequency}\label{subsec:adjoint-reduction}

For each $n\in\N$, we collect the terms of order $n$ in~\eqref{eq:model}
over all centres $h$ for which $n\le D_{R_h}$. Define $E_n\subset E$
and $Z_n:\Z^d\to\C$ by
\begin{equation}\label{eq:Zn}
\begin{aligned}
  E_n&=\{h\in E:n\le D_{R_h}\},\\
  Z_n(y)&=\sum_{h\in E_n}\varepsilon_h\,W_{D_{R_h},r_h^2,n}(h-y)\,
     P_{r_h,S_{n,R_h}}(h-y),\qquad y\in\Z^d .
\end{aligned}
\end{equation}
The set $E_n$ is empty, and $Z_n=0$, as soon as $n>\max_{h\in E}D_{R_h}$.
Inserting the definition~\eqref{eq:model} of $\K_{r_h}$ and interchanging
the sums over $h$ and $n$ we obtain
\begin{equation}\label{eq:K-as-Zn}
  \sum_{h\in E}\varepsilon_h\,\K_{r_h}(h-y)=\kappa_d\sum_{n=1}^{\infty}Z_n(y),
  \qquad y\in\Z^d ,
\end{equation}
where only finitely many $Z_n$ are nonzero. We group the orders into
dyadic intervals $[M,2M)$, $M\in\D$, to obtain a bound that decays with $M$.

\begin{proposition}\label{prop:shell}
For every $M\in\D$,
\begin{equation}\label{eq:shell}
  \norm[\Big]{\sum_{M\le n<2M}Z_n}_{p'_d}
  \le C_d\,M^{-\frac{1}{4(d-3)}}\,\abs{E}^{1/p'_d} .
\end{equation}
\end{proposition}

\begin{proof}[Proof of Proposition~\ref{prop:adjoint}, assuming
Proposition~\ref{prop:shell}]
By~\eqref{eq:K-as-Zn}, by the triangle inequality in $\ell^{p'_d}(\Z^d)$, and
by~\eqref{eq:shell} for every $M\in\D$, we have
\[
  \norm[\Big]{\sum_{h\in E}\varepsilon_h\,\K_{r_h}(h-\,\cdot\,)}_{p'_d}
  \le\kappa_d\sum_{M\in\D}\norm[\Big]{\sum_{M\le n<2M}Z_n}_{p'_d}
  \le C_d\,\abs{E}^{1/p'_d}\sum_{j=0}^{\infty}2^{-\frac{j}{4(d-3)}}
  \le C_d\,\abs{E}^{1/p'_d} ,
\]
which is~\eqref{eq:adjoint-goal}.
\end{proof}

For a single order $n$, Lemma~\ref{lem:transfer} in
Section~\ref{subsec:single-order} gives an $\ell^t$ bound for $Z_n$
when $2\le t<d$. At $t=p'_d$ we get
$\norm{Z_n}_{p'_d}\le C_dn^{-1}\abs{E}^{1/p'_d}$.
Since $\sum_{M\le n<2M}n^{-1}$ is comparable to $1$, the triangle
inequality alone gives no decay in $M$.

Instead we count, for each $\xi\in\R^d$, the orders $M\le n<2M$
for which $\widehat Z_n(\xi)\ne0$. The Fourier support estimate
(Lemma~\ref{lem:Z-support}) and the count of rational points
(Lemma~\ref{lem:line}) in Section~\ref{subsec:collinear} show that
there are at most $\sqrt d\,M^{1/2}$ such orders. In
Section~\ref{subsec:shell-proof} we use this count in Plancherel's
identity and interpolate the resulting $\ell^2$ bound for
$\sum_{M\le n<2M}Z_n$ with an $\ell^{2d/3}$ bound to prove
Proposition~\ref{prop:shell}.

\subsection{The estimate for a single order}\label{subsec:single-order}

We estimate $Z_n$ by using the periodicity of $W_{D_{R_h},r_h^2,n}$
to separate the residues modulo $n$ from the summation over the lattice.
\begin{lemma}\label{lem:transfer}
For every $n\in\N$ and every real number $t$ with $2\le t<d$,
\begin{equation}\label{eq:transfer}
  \norm{Z_n}_{t}\le C_{d,t}\,n^{1-d/t}\,\abs{E_n}^{1/t} .
\end{equation}
\end{lemma}

Fix $2\le t<d$ and let $v=t/(t-1)$ be its conjugate exponent. Then
\begin{equation}\label{eq:v-range}
  \frac{d}{d-1}<v\le2,\qquad 1-d+\frac dv=1-\frac dt .
\end{equation}
By duality, \eqref{eq:transfer} is equivalent to the statement that for
every finitely supported $F:\Z^d\to\C$,
\begin{equation}\label{eq:transfer-dual}
  \Bigl|\sum_{y\in\Z^d}Z_n(y)\,F(y)\Bigr|
  \le C_{d,t}\,n^{1-d/t}\,\abs{E_n}^{1/t}\,\norm{F}_v .
\end{equation}
For $h\in E_n$, the summand in~\eqref{eq:Zn} is $\varepsilon_h$ times
the product of $W_{D_{R_h},r_h^2,n}$ and $P_{r_h,S_{n,R_h}}$ evaluated
at $h-y$. To separate the two factors in the sum over $y$, we write
\[
  h=nz+s,\qquad y=nw+s',\qquad z,w\in\Z^d,\quad s,s'\in\{0,\dots,n-1\}^d .
\]
By periodicity,
$W_{D_{R_h},r_h^2,n}(h-y)=W_{D_{R_h},r_h^2,n}(s-s')$.
After rescaling by $n$, the argument of the smoothed spherical measure
is $z-w+(s-s')/n$. We expand the smoothed measure as a
Fourier series in the shift $(s-s')/n\in(-1,1)^d$ (Lemma~\ref{lem:shift}). For each Fourier mode
we can then estimate the convolution in $s'$ by the maximal function
$\A_n$ of Lemma~\ref{lem:finite} and the sum over $w$ by a maximal
function $\M$ on $\Z^d$. We first prove the $\ell^v$ bound for $\M$
using Stein's spherical maximal theorem (Lemma~\ref{lem:quotient}),
then prove the coefficient estimates in Lemma~\ref{lem:shift}.

\subsubsection*{A maximal function on the lattice}
For $u>0$ define $\Phi,\Phi_u:\R^d\to(0,\infty)$ by
\begin{equation}\label{eq:Phi}
  \Phi(x)=(1+\abs{x})^{-d-1},\qquad
  \Phi_u(x)=u^{-d}\,\Phi(x/u)\qquad(x\in\R^d,\ u>0).
\end{equation}
For a finitely supported $\Theta:\Z^d\to[0,\infty)$ define
$\M\Theta:\Z^d\to[0,\infty)$ by
\begin{equation}\label{eq:M-def}
  \M\Theta(z)=\sup_{u\ge1}\,\sup_{\rho>0}\,\sum_{w\in\Z^d}
     (\Phi_u*\sigma_\rho)(z-w)\,\Theta(w),\qquad z\in\Z^d ,
\end{equation}
where
$(\Phi_u*\sigma_\rho)(x)=\int_{\R^d}\Phi_u(x-\theta)\,\dd\sigma_\rho(\theta)$
for $x\in\R^d$.

\begin{lemma}\label{lem:quotient}
Let $v$ be a real number with $\tfrac{d}{d-1}<v<\infty$. For every finitely
supported $\Theta:\Z^d\to[0,\infty)$,
\begin{equation}\label{eq:quotient}
  \norm{\M\Theta}_{v}\le C_{d,v}\,\norm{\Theta}_{v} .
\end{equation}
\end{lemma}

\begin{proof}
To prove~\eqref{eq:quotient}, we compare $\M\Theta$ with two maximal
functions on $\R^d$. Define $\widetilde\Theta:\R^d\to[0,\infty)$ by
$\widetilde\Theta(x)=\Theta(w)$ for $x\in w+[0,1)^d$, $w\in\Z^d$.
Then $\norm{\widetilde\Theta}_{L^v(\R^d)}=\norm{\Theta}_v$.
For a locally integrable $f:\R^d\to[0,\infty]$ and $x\in\R^d$ let
\[
  M_{\mathrm{sph}}f(x)=\sup_{\rho>0}(\sigma_\rho*f)(x),\qquad
  M_{\mathrm{HL}}f(x)=\sup_{\tau>0}\frac{1}{\omega_d\,\tau^d}
     \int_{\abs{x'}\le\tau}f(x-x')\,\dd x'
\]
be the spherical maximal function and the Hardy--Littlewood maximal
function, respectively. Here $\omega_d$ is the volume of the unit ball
in $\R^d$. Since $d\ge3$ and $v>\tfrac{d}{d-1}$, we may apply the
Hardy--Littlewood maximal theorem followed by Stein's spherical
maximal theorem~\cite{Stein} to obtain
\begin{equation}\label{eq:stein-hl}
  \norm{M_{\mathrm{HL}}(M_{\mathrm{sph}}\widetilde\Theta)}_{L^v(\R^d)}
  \le C_{d,v}\,\norm{M_{\mathrm{sph}}\widetilde\Theta}_{L^v(\R^d)}
  \le C_{d,v}\,\norm{\widetilde\Theta}_{L^v(\R^d)} .
\end{equation}
It therefore suffices to prove the pointwise bound
\begin{equation}\label{eq:M-pointwise}
  \M\Theta(z)\le C_d\,M_{\mathrm{HL}}(M_{\mathrm{sph}}\widetilde\Theta)(x)
  \qquad\text{for all } z\in\Z^d \text{ and all } x\in z+[0,1)^d .
\end{equation}
Indeed, raising~\eqref{eq:M-pointwise} to the power $v$, integrating over
$x\in z+[0,1)^d$, summing over $z\in\Z^d$ and using~\eqref{eq:stein-hl}
gives~\eqref{eq:quotient}.

To prove~\eqref{eq:M-pointwise}, fix $u\ge1$, $\rho>0$, $z\in\Z^d$ and
$x\in z+[0,1)^d$. We compare the sum in~\eqref{eq:M-def} with an
integral over $\R^d$ by averaging over unit cubes. Since $u\ge1$,
for all $y,y'\in\R^d$ with $\abs{y-y'}\le\sqrt d$ we have
\begin{equation}\label{eq:Phi-shift}
  1+\frac{\abs{y'}}{u}\le1+\frac{\abs{y}+\sqrt d}{u}
  \le\bigl(1+\sqrt d\bigr)\Bigl(1+\frac{\abs{y}}{u}\Bigr),
  \qquad\text{hence}\qquad
  \Phi_u(y)\le\bigl(1+\sqrt d\bigr)^{d+1}\,\Phi_u(y').
\end{equation}
Let $w\in\Z^d$, $x'\in w+[0,1)^d$ and $\theta\in\R^d$. Both $x-z$ and
$x'-w$ belong to $[0,1)^d$, so that
\[
  \abs[\big]{(z-w-\theta)-(x-x'-\theta)}=\abs{(x'-w)-(x-z)}\le\sqrt d .
\]
By~\eqref{eq:Phi-shift} with $y=z-w-\theta$ and $y'=x-x'-\theta$,
\[
  \Phi_u(z-w-\theta)\le\bigl(1+\sqrt d\bigr)^{d+1}\,\Phi_u(x-x'-\theta),
\]
and integrating in $\theta$ with respect to $\sigma_\rho$ gives
$(\Phi_u*\sigma_\rho)(z-w)\le C_d\,(\Phi_u*\sigma_\rho)(x-x')$. Averaging
over $x'\in w+[0,1)^d$, multiplying by $\Theta(w)$ and summing over
$w\in\Z^d$ we obtain
\begin{equation}\label{eq:lattice-to-Rd}
  \sum_{w\in\Z^d}(\Phi_u*\sigma_\rho)(z-w)\,\Theta(w)
  \le C_d\int_{\R^d}(\Phi_u*\sigma_\rho)(x-x')\,\widetilde\Theta(x')\,\dd x'
  =C_d\,\bigl(\Phi_u*(\sigma_\rho*\widetilde\Theta)\bigr)(x).
\end{equation}

To bound the convolution on the right of~\eqref{eq:lattice-to-Rd},
let $f:\R^d\to[0,\infty)$ be given by $f=\sigma_\rho*\widetilde\Theta$, so that
$0\le f\le M_{\mathrm{sph}}\widetilde\Theta$. We estimate
$(\Phi_u*f)(x)$ by averages of $f$ over balls centred at $x$. We have
$\Phi_u(x')\le u^{-d}$ if $\abs{x'}\le u$, and
$\Phi_u(x')\le u^{-d}\,2^{-(i-1)(d+1)}$ if $2^{i-1}u<\abs{x'}\le2^iu$,
$i\in\N$. Since the ball of radius $2^iu$ has volume $\omega_d(2^iu)^d$,
\begin{align*}
  (\Phi_u*f)(x)
  &\le\sum_{i=0}^{\infty}u^{-d}\,2^{-(i-1)(d+1)}
     \int_{\abs{x'}\le2^iu}f(x-x')\,\dd x'\\
  &\le\omega_d\sum_{i=0}^{\infty}2^{-(i-1)(d+1)}\,2^{id}\,M_{\mathrm{HL}}f(x)
  \le C_d\,M_{\mathrm{HL}}(M_{\mathrm{sph}}\widetilde\Theta)(x).
\end{align*}
Using the bound for $\Phi_u*f$ in~\eqref{eq:lattice-to-Rd}, we obtain
\[
  \sum_{w\in\Z^d}(\Phi_u*\sigma_\rho)(z-w)\,\Theta(w)
  \le C_d\,M_{\mathrm{HL}}(M_{\mathrm{sph}}\widetilde\Theta)(x).
\]
Since the bound is uniform in $u\ge1$ and $\rho>0$, taking the
supremum over $u$ and $\rho$ gives~\eqref{eq:M-pointwise}.
\end{proof}

\subsubsection*{Fourier expansion in the shift}
To expand $P_{\rho,u}(j+\zeta)$ in the variable $\zeta\in[-1,1]^d$,
we fix a function $\psi\in C_c^\infty(\R^d)$ with
\begin{equation}\label{eq:psi}
  \supp\psi\subset(-3,3)^d,\qquad
  \psi(\zeta)=1\ \text{ for }\ \zeta\in[-1,1]^d .
\end{equation}
Recall the functions $P_{\rho,u}=\phi_u*\sigma_\rho$ from~\eqref{eq:P}. For
$u\ge1$, $\rho>0$, $j\in\Z^d$ and $k\in\Z^d$ we define
\begin{equation}\label{eq:c-def}
  c_k^{u,\rho}(j)=8^{-d}\int_{[-4,4]^d}\psi(\zeta)\,P_{\rho,u}(j+\zeta)\,
     e\Bigl(-\frac{k\cdot\zeta}{8}\Bigr)\,\dd\zeta .
\end{equation}

\begin{lemma}\label{lem:shift}
Let $u\ge1$, $\rho>0$ and $j\in\Z^d$. Then, for every $k\in\Z^d$,
\begin{equation}\label{eq:shiftcoeff}
  \abs{c_k^{u,\rho}(j)}\le C_d\,(1+\abs{k})^{-d-2}\,(\Phi_u*\sigma_\rho)(j),
\end{equation}
and, for every $\zeta\in[-1,1]^d$,
\begin{equation}\label{eq:shift-expansion}
  P_{\rho,u}(j+\zeta)=\sum_{k\in\Z^d}c_k^{u,\rho}(j)\,
     e\Bigl(\frac{k\cdot\zeta}{8}\Bigr),
\end{equation}
where the sum over $k$ in~\eqref{eq:shift-expansion} converges absolutely.
\end{lemma}

\begin{proof}
Define $f:\R^d\to\C$ by $f(\zeta)=\psi(\zeta)\,P_{\rho,u}(j+\zeta)$. This is a
smooth function supported in $(-3,3)^d$, and the numbers $c_k^{u,\rho}(j)$,
$k\in\Z^d$, are the Fourier coefficients of its $8\Z^d$-periodic extension.

For $k\in\Z^d\setminus\{0\}$ we shall obtain~\eqref{eq:shiftcoeff} by
integrating by parts $d+2$ times in~\eqref{eq:c-def}. We first bound the derivatives
of $f$. Let $\gamma\in\Z_{\ge0}^d$ be a multi-index with
$\abs{\gamma}=\gamma_1+\dots+\gamma_d\le d+2$. Since $\phi$ is a Schwartz
function and $u\ge1$, for every $x\in\R^d$,
\[
  \abs{\partial^\gamma\phi_u(x)}
  =u^{-d-\abs{\gamma}}\,\abs{(\partial^\gamma\phi)(x/u)}
  \le C_d\,u^{-d}\Bigl(1+\frac{\abs{x}}{u}\Bigr)^{-d-1}=C_d\,\Phi_u(x).
\]
The computation in~\eqref{eq:Phi-shift}, with $3\sqrt d$ in place of
$\sqrt d$, shows that
$\Phi_u(x+\zeta)\le(1+3\sqrt d)^{d+1}\Phi_u(x)$ for all $x\in\R^d$ and all
$\zeta\in[-3,3]^d$, because $\abs{\zeta}\le3\sqrt d$. Differentiating under
the integral
in~\eqref{eq:P} we get, for $\zeta\in[-3,3]^d$,
\begin{align*}
  \abs[\big]{\partial_\zeta^\gamma\bigl[P_{\rho,u}(j+\zeta)\bigr]}
  &\le\int_{\R^d}\abs{\partial^\gamma\phi_u(j+\zeta-\theta)}\,\dd\sigma_\rho(\theta)\\
  &\le C_d\int_{\R^d}\Phi_u(j-\theta)\,\dd\sigma_\rho(\theta)
  =C_d\,(\Phi_u*\sigma_\rho)(j).
\end{align*}
By the Leibniz rule, and since the derivatives of $\psi$ of order at most
$d+2$ are bounded by a constant $C_d$,
\begin{equation}\label{eq:f-derivatives}
  \sup_{\zeta\in\R^d}\abs{\partial^\gamma f(\zeta)}
  \le C_d\,(\Phi_u*\sigma_\rho)(j)
  \qquad\text{for all multi-indices }\gamma\text{ with }\abs{\gamma}\le d+2 .
\end{equation}

For $k=0$, \eqref{eq:shiftcoeff} follows from~\eqref{eq:c-def}
and~\eqref{eq:f-derivatives} with $\gamma=0$. Let $k\ne0$ and choose
$i\in\{1,\dots,d\}$ with $\abs{k_i}=\abs{k}_\infty$. Integrating by parts
$d+2$ times in the variable $\zeta_i$ in~\eqref{eq:c-def}, with no boundary
terms because $f$ is supported in $(-3,3)^d$, we get
\[
  \abs{c_k^{u,\rho}(j)}
  \le8^{-d}\Bigl(\frac{8}{2\pi\abs{k_i}}\Bigr)^{d+2}
     \int_{[-4,4]^d}\abs{\partial_{\zeta_i}^{d+2}f(\zeta)}\,\dd\zeta
  \le C_d\,\abs{k}_\infty^{-d-2}\,(\Phi_u*\sigma_\rho)(j),
\]
by~\eqref{eq:f-derivatives}. Since
$\abs{k}_\infty\ge\abs{k}/\sqrt d\ge(1+\abs{k})/(2\sqrt d)$ for
$k\in\Z^d\setminus\{0\}$, this gives~\eqref{eq:shiftcoeff}.

Since $\sum_{k\in\Z^d}(1+\abs{k})^{-d-2}<\infty$, it follows
from~\eqref{eq:shiftcoeff} that $\sum_{k\in\Z^d}\abs{c_k^{u,\rho}(j)}<\infty$.
Hence the Fourier series of the continuous $8\Z^d$-periodic extension of
$f$ converges absolutely and uniformly to this extension. On $[-4,4]^d$ the
extension coincides with $f$, and $f(\zeta)=P_{\rho,u}(j+\zeta)$ for
$\zeta\in[-1,1]^d$ by~\eqref{eq:psi}. This proves~\eqref{eq:shift-expansion}.
\end{proof}

\begin{proof}[Proof of Lemma~\ref{lem:transfer}]
Let $n\in\N$ and $2\le t<d$, let $v=t/(t-1)$, and let $F:\Z^d\to\C$ be
finitely supported. To prove~\eqref{eq:transfer-dual}, we write the
pairing with $F$ as a sum over the centres $h\in E_n$. For each such
$h$ put
\[
  W_h=W_{D_{R_h},r_h^2,n},\qquad P_h=P_{r_h,S_{n,R_h}},\qquad
  \Lambda_h=\sum_{y\in\Z^d}W_h(h-y)\,P_h(h-y)\,F(y),
\]
so that, by~\eqref{eq:Zn},
\begin{equation}\label{eq:pairing}
  \sum_{y\in\Z^d}Z_n(y)\,F(y)=\sum_{h\in E_n}\varepsilon_h\,\Lambda_h .
\end{equation}
We first separate the residue and quotient variables in $\Lambda_h$.
We then estimate $\abs{\Lambda_h}$ uniformly in $r_h$ and $R_h$ using
$\A_n$ on the residue classes and $\M$ on the lattice. Finally, we
sum over $h\in E_n$ in~\eqref{eq:pairing} using the $\ell^v(\Z^d)$
bound for $\M$ and the $L^v(\G_n)$ bound for $\A_n$.

\step{Step 1. Separating the variables in $\Lambda_h$.}
We use $[n]^d=\{0,1,\dots,n-1\}^d$ as representatives of
$\G_n=(\Z/n\Z)^d$. Each $y\in\Z^d$ has a unique representation
$y=nw+s'$ with $w\in\Z^d$ and $s'\in[n]^d$. For $w,k\in\Z^d$
define $F_{w,k}:\G_n\to\C$ by
\begin{equation}\label{eq:Fwk}
  F_{w,k}(s')=e\Bigl(-\frac{k\cdot s'}{8n}\Bigr)\,F(nw+s'),\qquad s'\in[n]^d .
\end{equation}
Now fix $h\in E_n$ and write $h=nz+s$ with $z\in\Z^d$ and $s\in[n]^d$. Let
\[
  u_h=\frac{S_{n,R_h}}{n}=R_h^{1/3}\ge1,\qquad\rho_h=\frac{r_h}{n}.
\]
We claim that
\begin{equation}\label{eq:Lambda-identity}
  \Lambda_h=\sum_{k\in\Z^d}e\Bigl(\frac{k\cdot s}{8n}\Bigr)
     \sum_{w\in\Z^d}c_k^{u_h,\rho_h}(z-w)\,(W_h*F_{w,k})(s),
\end{equation}
where $W_h*F_{w,k}$ is the convolution on $\G_n$ defined in
Section~\ref{subsec:finite}. To prove~\eqref{eq:Lambda-identity}, we
first rescale the smoothed measure. For $r,S>0$ and $x\in\R^d$ we have
\begin{equation}\label{eq:rescale}
  P_{r,S}(nx)=n^{-d}\,P_{r/n,\,S/n}(x).
\end{equation}
Indeed, the image of $\sigma_r$ under $\theta\mapsto\theta/n$ is
$\sigma_{r/n}$, so that
\[
  P_{r,S}(nx)=\int_{\R^d}S^{-d}\,\phi\Bigl(\frac{nx-\theta}{S}\Bigr)\dd\sigma_r(\theta)
  =n^{-d}\int_{\R^d}\Bigl(\frac{S}{n}\Bigr)^{-d}
     \phi\Bigl(\frac{x-\theta'}{S/n}\Bigr)\dd\sigma_{r/n}(\theta') .
\]
Now for $w\in\Z^d$ and $s'\in[n]^d$ we have $h-(nw+s')=n(z-w)+(s-s')$ with
$(s-s')/n\in(-1,1)^d$. By~\eqref{eq:rescale} and by
Lemma~\ref{lem:shift}, applied with $u=u_h$, $\rho=\rho_h$, $j=z-w$ and
$\zeta=(s-s')/n$,
\begin{equation}\label{eq:P-expanded}
\begin{aligned}
  P_h\bigl(h-(nw+s')\bigr)
  &=n^{-d}\,P_{\rho_h,u_h}\Bigl(z-w+\frac{s-s'}{n}\Bigr)\\
  &=n^{-d}\sum_{k\in\Z^d}c_k^{u_h,\rho_h}(z-w)\,
     e\Bigl(\frac{k\cdot s}{8n}\Bigr)\,e\Bigl(-\frac{k\cdot s'}{8n}\Bigr).
\end{aligned}
\end{equation}
By periodicity, $W_h(h-(nw+s'))=W_h(s-s')$. In the sum defining
$\Lambda_h$ we substitute $y=nw+s'$ and use~\eqref{eq:P-expanded}.
Since $F$ has finite support, only finitely many pairs $(w,s')$
contribute. Absolute convergence of the sum over $k$
in~\eqref{eq:P-expanded} therefore allows us to sum over $s'$ first.
We obtain
\[
  \Lambda_h=\sum_{k\in\Z^d}e\Bigl(\frac{k\cdot s}{8n}\Bigr)
     \sum_{w\in\Z^d}c_k^{u_h,\rho_h}(z-w)\;
     n^{-d}\sum_{s'\in[n]^d}W_h(s-s')\,e\Bigl(-\frac{k\cdot s'}{8n}\Bigr)F(nw+s'),
\]
where the sum over $s'$ multiplied by $n^{-d}$ equals
$(W_h*F_{w,k})(s)$ by~\eqref{eq:Fwk}. This proves~\eqref{eq:Lambda-identity}.

\step{Step 2. A pointwise bound for $\Lambda_h$.}
For $s\in[n]^d$ and $k\in\Z^d$ we define a finitely supported function
$\Theta_{s,k}:\Z^d\to[0,\infty)$ by
\begin{equation}\label{eq:Theta}
  \Theta_{s,k}(w)=\A_nF_{w,k}(s),\qquad w\in\Z^d ,
\end{equation}
where $\A_n$ is defined in~\eqref{eq:An}. Indeed, $F_{w,k}$ vanishes
identically unless the set $nw+[n]^d$ meets the support of $F$, so
$\Theta_{s,k}$ has finite support. We claim that for $h=nz+s\in E_n$,
\begin{equation}\label{eq:Lambda-bound}
  \abs{\Lambda_h}\le C_d\sum_{k\in\Z^d}(1+\abs{k})^{-d-2}\,
     \M\Theta_{s,k}(z).
\end{equation}
Indeed, $W_h=W_{D,m,n}$ with $D=D_{R_h}\in\N$ and $m=r_h^2\in\Z$, so that
$\abs{(W_h*F_{w,k})(s)}\le\A_nF_{w,k}(s)=\Theta_{s,k}(w)$ by the
definition~\eqref{eq:An}. In~\eqref{eq:Lambda-identity} we now use
\eqref{eq:shiftcoeff} with $u_h=R_h^{1/3}\ge1$ and $\rho_h=r_h/n>0$.
These values occur in the supremum defining $\M$ in~\eqref{eq:M-def},
so
\begin{align*}
  \abs{\Lambda_h}
  &\le C_d\sum_{k\in\Z^d}(1+\abs{k})^{-d-2}
     \sum_{w\in\Z^d}(\Phi_{u_h}*\sigma_{\rho_h})(z-w)\,\Theta_{s,k}(w)\\
  &\le C_d\sum_{k\in\Z^d}(1+\abs{k})^{-d-2}\,\M\Theta_{s,k}(z).
\end{align*}
The bound in~\eqref{eq:Lambda-bound} is uniform in $r_h$ and $R_h$.

\step{Step 3. Summing over the centres $h\in E_n$.}
By~\eqref{eq:pairing}, $\abs{\varepsilon_h}\le1$ and~\eqref{eq:Lambda-bound},
\[
  \Bigl|\sum_{y\in\Z^d}Z_n(y)\,F(y)\Bigr|
  \le C_d\sum_{k\in\Z^d}(1+\abs{k})^{-d-2}
     \sum_{\substack{z\in\Z^d,\ s\in[n]^d\\ nz+s\in E_n}}\M\Theta_{s,k}(z).
\]
Fix $k\in\Z^d$. Each $h\in E_n$ determines exactly one pair $(z,s)$
with $h=nz+s$ and $s\in[n]^d$. H\"older's inequality with exponents
$t$ and $v$ on these $\abs{E_n}$ pairs gives
\begin{equation}\label{eq:holder-h}
  \sum_{\substack{z\in\Z^d,\ s\in[n]^d\\ nz+s\in E_n}}\M\Theta_{s,k}(z)
  \le\abs{E_n}^{1/t}\Bigl(\sum_{s\in[n]^d}\sum_{z\in\Z^d}
     \bigl(\M\Theta_{s,k}(z)\bigr)^v\Bigr)^{1/v}.
\end{equation}
To estimate the sum of $\bigl(\M\Theta_{s,k}(z)\bigr)^v$
in~\eqref{eq:holder-h}, we first sum over $z$ for each fixed $s$.
Since $v>d/(d-1)$ by~\eqref{eq:v-range}, Lemma~\ref{lem:quotient}
and~\eqref{eq:Theta} give
\[
  \sum_{s\in[n]^d}\sum_{z\in\Z^d}\bigl(\M\Theta_{s,k}(z)\bigr)^v
  \le C_{d,v}\sum_{s\in[n]^d}\sum_{w\in\Z^d}\Theta_{s,k}(w)^v
  =C_{d,v}\sum_{w\in\Z^d}\sum_{s\in\G_n}\bigl(\A_nF_{w,k}(s)\bigr)^v .
\]
For each $w\in\Z^d$, we apply Lemma~\ref{lem:finite} to $F_{w,k}$
with $1<v\le2$. Raising~\eqref{eq:finite} to the power $v$ and
multiplying by $n^d$ to pass to counting measure, we obtain
\[
  \sum_{s\in\G_n}\bigl(\A_nF_{w,k}(s)\bigr)^v
  \le C_d\,n^{v(1-d+d/v)}\sum_{s'\in\G_n}\abs{F_{w,k}(s')}^v
  =C_d\,n^{v(1-d/t)}\sum_{s'\in[n]^d}\abs{F(nw+s')}^v ,
\]
where we used~\eqref{eq:v-range} and $\abs{F_{w,k}(s')}=\abs{F(nw+s')}$.
As $w$ ranges over $\Z^d$ and $s'$ over $[n]^d$, the point $nw+s'$
runs through $\Z^d$ exactly once. Thus
\[
  \sum_{s\in[n]^d}\sum_{z\in\Z^d}\bigl(\M\Theta_{s,k}(z)\bigr)^v
  \le C_{d,v}\,n^{v(1-d/t)}\,\norm{F}_v^v .
\]
Taking the $v$-th root and substituting into~\eqref{eq:holder-h}
bounds the sum over $nz+s\in E_n$ by
$C_{d,v}\abs{E_n}^{1/t}n^{1-d/t}\norm{F}_v$, uniformly in $k$.
Since $\sum_{k\in\Z^d}(1+\abs{k})^{-d-2}<\infty$, we conclude that
\[
  \Bigl|\sum_{y\in\Z^d}Z_n(y)\,F(y)\Bigr|
  \le C_{d,t}\,\abs{E_n}^{1/t}\,n^{1-d/t}\,\norm{F}_v ,
\]
which is~\eqref{eq:transfer-dual}. By duality, this
proves~\eqref{eq:transfer}.
\end{proof}

\subsection{Fourier supports and collinear rational points}\label{subsec:collinear}

To count the orders $n$ for which $\widehat Z_n(\xi)\ne0$ at a fixed
$\xi\in\R^d$, we first separate the individual frequencies in $Z_n$.
For $n\in\N$ and $\beta\in\Q^d/\Z^d$ with $\ord(\beta)=n$ define
$Z_{n,\beta}:\Z^d\to\C$ by
\begin{equation}\label{eq:Znbeta}
  Z_{n,\beta}(y)=\sum_{h\in E_n}\varepsilon_h\,b_{D_{R_h},r_h^2}(\beta)\,
     e\bigl(\beta\cdot(h-y)\bigr)\,P_{r_h,S_{n,R_h}}(h-y),\qquad y\in\Z^d .
\end{equation}
By the definition~\eqref{eq:W} of $W_{D_{R_h},r_h^2,n}$ and by~\eqref{eq:Zn},
\begin{equation}\label{eq:Zn-split}
  Z_n=\sum_{\substack{\beta\in\Q^d/\Z^d\\ \ord(\beta)=n}}Z_{n,\beta}.
\end{equation}
Each $Z_{n,\beta}$ belongs to $\ell^1(\Z^d)$, since it is a finite sum of
Schwartz functions restricted to $\Z^d$.

\begin{lemma}\label{lem:Z-support}
Let $n\in\N$, let $\beta\in\Q^d/\Z^d$ with $\ord(\beta)=n$, and let
$\xi\in\R^d$. If $\widehat{Z_{n,\beta}}(\xi)\ne0$, then there is a
representative $\gamma\in\Q^d$ of the class $-\beta$ such that
\begin{equation}\label{eq:Z-support}
  \abs{\xi-\gamma}_\infty\le\frac{1}{100}\,n^{-3/2}.
\end{equation}
\end{lemma}

\begin{proof}
Fix $h\in E_n$ and a representative $\gamma_0\in\Q^d$ of $\beta$, and let
$r=r_h$, $S=S_{n,R_h}$. Substituting $x=h-y$ and applying the Poisson
summation formula~\eqref{eq:poisson} to the Schwartz function
$u\mapsto P_{r,S}(u)$ at the point $-(\xi+\gamma_0)$, we get
\begin{align}
  \sum_{y\in\Z^d}e\bigl(\gamma_0\cdot(h-y)\bigr)\,P_{r,S}(h-y)\,e(-y\cdot\xi)
  &=e(-h\cdot\xi)\sum_{x\in\Z^d}P_{r,S}(x)\,e\bigl(x\cdot(\xi+\gamma_0)\bigr)
     \notag\\
  &=e(-h\cdot\xi)\sum_{k\in\Z^d}\widehat{P_{r,S}}(-\xi-\gamma_0+k).
     \label{eq:Z-support-poisson}
\end{align}
By~\eqref{eq:P-hat} and~\eqref{eq:chi}, $\widehat{P_{r,S}}(\zeta)=0$ unless
$\abs{\zeta}_\infty\le(100S)^{-1}$. Since $h\in E_n$ means $n\le D_{R_h}$,
we have $S=S_{n,R_h}\ge n^{3/2}$ by~\eqref{eq:parameter-ranges}. Hence the
left-hand side of~\eqref{eq:Z-support-poisson} vanishes unless
$\abs{\xi-(k-\gamma_0)}_\infty\le\tfrac1{100}n^{-3/2}$ for some $k\in\Z^d$. By~\eqref{eq:Znbeta}, we obtain
$\widehat{Z_{n,\beta}}(\xi)$ by multiplying~\eqref{eq:Z-support-poisson}
by $\varepsilon_h\,b_{D_{R_h},r_h^2}(\beta)$ and summing over $h\in E_n$.
If $\widehat{Z_{n,\beta}}(\xi)\ne0$, at least one centre contributes
a nonzero term. For that centre, $\gamma=k-\gamma_0$ represents
$-\beta$ and satisfies~\eqref{eq:Z-support}.
\end{proof}

For $M\le n<2M$, the representatives in~\eqref{eq:Z-support} all lie
in a cube of side $\tfrac1{50}M^{-3/2}$ centred at $\xi$. We now count
the rational points of these orders in such a cube.
\begin{lemma}\label{lem:line}
Let $M\ge1$ be a real number and let $\xi_0\in\R^d$. Let
\[
  \mathcal B=\Bigl\{\gamma\in\Q^d:\ M\le\ord(\gamma)<2M,\
     \abs{\gamma-\xi_0}_\infty\le\frac{1}{100}\,M^{-3/2}\Bigr\}.
\]
Then all points of $\mathcal B$ lie on one line in $\R^d$, and
\begin{equation}\label{eq:line-count}
  \abs{\mathcal B}\le1+\frac{2\sqrt d}{25}\,M^{1/2}\le\sqrt d\,M^{1/2}.
\end{equation}
\end{lemma}

\begin{proof}
We first show that the points of $\mathcal B$ are collinear.
Suppose that $\gamma^{(1)},\gamma^{(2)},\gamma^{(3)}\in\mathcal B$ are not
collinear. Then $\gamma^{(2)}-\gamma^{(1)}$ and $\gamma^{(3)}-\gamma^{(1)}$
are linearly independent, so there are indices $1\le i<j\le d$ with
\[
  \Delta=\det\begin{pmatrix}
    \gamma^{(2)}_i-\gamma^{(1)}_i & \gamma^{(2)}_j-\gamma^{(1)}_j\\[2pt]
    \gamma^{(3)}_i-\gamma^{(1)}_i & \gamma^{(3)}_j-\gamma^{(1)}_j
  \end{pmatrix}
  =\det\begin{pmatrix}
    1 & \gamma^{(1)}_i & \gamma^{(1)}_j\\[2pt]
    1 & \gamma^{(2)}_i & \gamma^{(2)}_j\\[2pt]
    1 & \gamma^{(3)}_i & \gamma^{(3)}_j
  \end{pmatrix}\ne0 .
\]
Let $n_k=\ord(\gamma^{(k)})$ for $k=1,2,3$. Multiplying row $k$ of
the $3\times3$ matrix by $n_k$ for each $k=1,2,3$ gives an integer
matrix with nonzero determinant $n_1n_2n_3\Delta$. Since $n_k<2M$,
\[
  \abs{\Delta}\ge\frac{1}{n_1n_2n_3}>\frac{1}{8M^3}.
\]
On the other hand, any two points of $\mathcal B$ differ by at most
$\tfrac{2}{100}M^{-3/2}$ in each coordinate, so each entry of the
$2\times2$ matrix has absolute value at most $\tfrac1{50}M^{-3/2}$, and
\[
  \abs{\Delta}\le2\Bigl(\frac{1}{50}M^{-3/2}\Bigr)^2=\frac{1}{1250\,M^3}.
\]
This contradicts $\abs{\Delta}>1/(8M^3)$. Thus every triple in
$\mathcal B$ is collinear, so $\mathcal B$ lies on a single line.

We can now bound $\abs{\mathcal B}$ by comparing the diameter of the
cube with the distance between distinct points on this line.
For distinct $\gamma,\gamma'\in\mathcal B$, the vector
$\ord(\gamma)\ord(\gamma')(\gamma-\gamma')$ belongs to $\Z^d\setminus\{0\}$,
and therefore
\[
  \abs{\gamma-\gamma'}\ge\abs{\gamma-\gamma'}_\infty
  \ge\frac{1}{\ord(\gamma)\ord(\gamma')}>\frac{1}{4M^2}.
\]
The set $\mathcal B$ is contained in a line and in a cube of side length
$\tfrac1{50}M^{-3/2}$, hence in a line segment of length at most
$\tfrac{\sqrt d}{50}M^{-3/2}$. A segment of length $\Lambda$ contains at most
$1+\Lambda/\delta$ points with mutual distances greater than $\delta$. With
$\Lambda=\tfrac{\sqrt d}{50}M^{-3/2}$ and $\delta=\tfrac{1}{4M^2}$ this
gives $\abs{\mathcal B}\le1+\tfrac{2\sqrt d}{25}M^{1/2}$. Finally,
$1+\tfrac{2\sqrt d}{25}M^{1/2}\le\bigl(1+\tfrac{2\sqrt d}{25}\bigr)M^{1/2}
\le\sqrt d\,M^{1/2}$, because $M\ge1$ and
$1+\tfrac{2\sqrt d}{25}\le\sqrt d$ for $d\ge5$.
\end{proof}

\begin{remark}\label{rem:sharp}
The exponent $\tfrac12$ in~\eqref{eq:line-count} cannot be improved. Let
$M\in\N$ and $\xi_0=(1/M,0,\dots,0)$. For every integer $n$ with
$M\le n\le M+\tfrac1{100}M^{1/2}$ the point $\gamma_n=(1/n,0,\dots,0)$ has
order $n\in[M,2M)$, and
\[
  \abs{\gamma_n-\xi_0}_\infty=\frac{n-M}{nM}\le\frac{1}{100}\,M^{-3/2}.
\]
Thus $\mathcal B$ contains at least $\tfrac1{100}M^{1/2}$ points.
To count the functions $\xi\mapsto\chi(S_{n,R}(\xi-\gamma_n))$
in~\eqref{eq:V-multiplier} that equal $1$ at $\xi_0$, choose $R\in\D$ with
$(2M)^{3/2}\le R<2(2M)^{3/2}$. Every integer $n\in[M,2M)$ then
satisfies $n\le D_R$ and
$S_{n,R}=nR^{1/3}\le4M^{3/2}$. For
$M\le n\le M+\tfrac1{800}M^{1/2}$ we get
\[
  S_{n,R}\,\abs{\xi_0-\gamma_n}_\infty
  \le4M^{3/2}\cdot\frac{n-M}{nM}\le\frac{1}{200},
  \qquad\text{so that}\qquad
  \chi\bigl(S_{n,R}(\xi_0-\gamma_n)\bigr)=1
\]
by~\eqref{eq:chi}. Hence at least $\tfrac1{800}M^{1/2}$ of the functions
$\xi\mapsto\chi(S_{n,R}(\xi-\gamma_n))$, $M\le n<2M$, are equal to $1$ at
the point $\xi_0$.
\end{remark}

\subsection{Proof of the estimate for a dyadic block of orders}\label{subsec:shell-proof}

We combine the count of rational points with the estimates for $Z_n$
at $t=2$ and $t=2d/3$.
\begin{proof}[Proof of Proposition~\ref{prop:shell}]
Let $M\in\D$ and
\[
  G_M=\sum_{M\le n<2M}Z_n .
\]
We must show that
$\norm{G_M}_{p'_d}\le C_dM^{-1/(4(d-3))}\abs{E}^{1/p'_d}$. Let
\[
  \vartheta=\frac{1}{d-3}\in(0,1),\qquad\text{so that}\qquad
  \frac{\vartheta}{2}+(1-\vartheta)\,\frac{3}{2d}
  =\frac{3+\vartheta(d-3)}{2d}=\frac{2}{d}=\frac{1}{p'_d} .
\]
By H\"older's inequality,
\begin{equation}\label{eq:interpolation}
  \norm{G_M}_{p'_d}\le\norm{G_M}_2^{\vartheta}\,\norm{G_M}_{2d/3}^{1-\vartheta}.
\end{equation}
We estimate the norms on the right of~\eqref{eq:interpolation} by
\begin{align}
  \norm{G_M}_{2d/3}&\le C_d\,M^{1/2}\,\abs{E}^{3/(2d)},
     \label{eq:shell-other}\\
  \norm{G_M}_{2}&\le C_d\,M^{\frac74-\frac d2}\,\abs{E}^{1/2}.
     \label{eq:shell-two}
\end{align}

For the $\ell^{2d/3}$ bound~\eqref{eq:shell-other}, we use the
triangle inequality and apply Lemma~\ref{lem:transfer}
with $t=\tfrac{2d}{3}\in[2,d)$, for which
$1-\tfrac dt=-\tfrac12$. Since $E_n\subset E$ and since there are $M$
integers $n$ in $[M,2M)$,
\[
  \norm{G_M}_{2d/3}\le\sum_{M\le n<2M}\norm{Z_n}_{2d/3}
  \le C_d\sum_{M\le n<2M}n^{-1/2}\,\abs{E_n}^{3/(2d)}
  \le C_d\,M\cdot M^{-1/2}\,\abs{E}^{3/(2d)} .
\]

For the $\ell^2$ bound~\eqref{eq:shell-two}, we gain a factor
$M^{-1/4}$ over the triangle inequality by counting the orders
$M\le n<2M$ for which $\widehat Z_n$ is nonzero at a given frequency.
Fix $\xi\in\R^d$. For each $n\in\N$
with $M\le n<2M$ and $\widehat Z_n(\xi)\ne0$, the finite
decomposition~\eqref{eq:Zn-split} gives a class $\beta\in\Q^d/\Z^d$
of order $n$ with $\widehat{Z_{n,\beta}}(\xi)\ne0$.
By Lemma~\ref{lem:Z-support}, $-\beta$ has
a representative $\gamma_n\in\Q^d$ satisfying
\begin{equation}\label{eq:order-support}
  \ord(\gamma_n)=n,\qquad
  \abs{\xi-\gamma_n}_\infty\le\frac{1}{100}\,n^{-3/2}
     \le\frac{1}{100}\,M^{-3/2}.
\end{equation}
By~\eqref{eq:order-support}, each $\gamma_n$ belongs to the set
$\mathcal B$ of Lemma~\ref{lem:line} with $\xi_0=\xi$, and distinct
orders give distinct points. Hence~\eqref{eq:line-count} gives
\begin{equation}\label{eq:overlap}
  \#\bigl\{n\in\N:M\le n<2M,\ \widehat Z_n(\xi)\ne0\bigr\}
  \le\abs{\mathcal B}\le\sqrt d\,M^{1/2}.
\end{equation}
Applying Cauchy--Schwarz to the sum of $\widehat Z_n(\xi)$ over the
orders counted in~\eqref{eq:overlap}, we obtain
\[
  \abs{\widehat{G_M}(\xi)}^2
  =\Bigl|\sum_{M\le n<2M}\widehat Z_n(\xi)\Bigr|^2
  \le\sqrt d\,M^{1/2}\sum_{M\le n<2M}\abs{\widehat Z_n(\xi)}^2 .
\]
We integrate over $[0,1)^d$ and use Plancherel's theorem and
Lemma~\ref{lem:transfer} with $t=2$ to obtain
\begin{align*}
  \norm{G_M}_2^2
  \le\sqrt d\,M^{1/2}\sum_{M\le n<2M}\norm{Z_n}_2^2
  &\le C_d\,M^{1/2}\sum_{M\le n<2M}n^{2-d}\,\abs{E_n}\\
  &\le C_d\,M^{1/2}\cdot M\cdot M^{2-d}\,\abs{E}
  =C_d\,M^{\frac72-d}\,\abs{E} .
\end{align*}
Taking square roots gives~\eqref{eq:shell-two}.

Inserting~\eqref{eq:shell-two} and~\eqref{eq:shell-other}
in~\eqref{eq:interpolation} we obtain
\[
  \norm{G_M}_{p'_d}
  \le C_d\,M^{\vartheta(\frac74-\frac d2)+(1-\vartheta)\frac12}\,
     \abs{E}^{\frac\vartheta2+(1-\vartheta)\frac{3}{2d}}
  =C_d\,M^{\vartheta(\frac74-\frac d2)+(1-\vartheta)\frac12}\,\abs{E}^{1/p'_d} .
\]
Since $\tfrac74-\tfrac d2-\tfrac12=-\tfrac{d-3}{2}-\tfrac14$ and
$\vartheta(d-3)=1$, the exponent of $M$ is
\[
  \vartheta\Bigl(\frac74-\frac d2\Bigr)+(1-\vartheta)\,\frac12
  =\frac12-\vartheta\,\frac{d-3}{2}-\frac{\vartheta}{4}
  =-\frac{\vartheta}{4}=-\frac{1}{4(d-3)} .
\]
Thus $\norm{G_M}_{p'_d}\le C_dM^{-1/(4(d-3))}\abs{E}^{1/p'_d}$,
as asserted in~\eqref{eq:shell}.
\end{proof}

\bibliographystyle{abbrv}
\bibliography{references}

\end{document}